\documentclass[reqno]{amsart}

\usepackage{amscd,amsmath,amssymb,amsthm}
\usepackage{mathrsfs}
\usepackage[pdfpagemode=UseNone,pdfstartview=FitH,hypertexnames=false]{hyperref}

\newcommand{\A}{{\mathcal A}}
\newcommand{\Ap}[1][]{A_p #1}
\newcommand{\abs}[1]{\left|#1\right|}
\newcommand{\bgset}[1]{\big\{#1\big\}}
\newcommand{\dualp}[3][]{\left(#2,#3\right)_{#1}}
\newcommand{\E}{\mathscr E}
\newcommand{\eps}{\varepsilon}
\newcommand{\F}{\mathscr F}
\newcommand{\halfthin}{\kern 0.08333em}
\DeclareMathOperator*{\esssup}{ess\,sup}
\newcommand{\comp}{\circ}
\newcommand{\I}{\mathscr I}
\newcommand{\tI}{\widetilde{I}_p}
\newcommand{\isom}{\approx}
\newcommand{\M}{\mathcal M}
\newcommand{\lplus}{\ln^{\!+}}
\newcommand{\lminus}{\ln^{\!-}}
\newcommand{\Gma}{G_{\mu,\alpha}}
\newcommand{\gma}{g_{\mu,\alpha}}
\newcommand{\half}{\frac{1}{2}}
\newcommand{\hquad}{\hspace{0.08in}}
\newcommand{\id}[1][]{\mathrm{id}_{#1}}
\newcommand{\incl}{\subset}
\newcommand{\norm}[2][]{\left\|#2\right\|_{#1}}
\renewcommand{\O}{\text{O}}
\renewcommand{\o}{\text{o}}
\newcommand{\PS}[1]{$(\text{PS})_{#1}$}
\newcommand{\pnorm}[2][]{\if #1'' \left|#2\right|_p \else \left|#2\right|_{#1} \fi}
\newcommand{\R}{\mathbb R}
\newcommand{\restr}[2]{\left.#1\right|_{#2}}
\newcommand{\seq}[1]{\left(#1\right)}
\newcommand{\set}[1]{\left\{#1\right\}}
\newcommand{\vol}[1]{\left|#1\right|}
\newcommand{\wto}{\rightharpoonup}
\newcommand{\Z}{\mathbb Z}
\newcommand{\N}{\mathbb N}
\newcommand{\X}{X^p_0(\Omega)}

\newenvironment{enumroman}{\begin{enumerate}
\renewcommand{\theenumi}{$(\roman{enumi})$}
\renewcommand{\labelenumi}{$(\roman{enumi})$}}{\end{enumerate}}

\newenvironment{properties}[1]{\begin{enumerate}
\renewcommand{\theenumi}{$(#1_\arabic{enumi})$}
\renewcommand{\labelenumi}{$(#1_\arabic{enumi})$}}{\end{enumerate}}

\theoremstyle{plain}
\newtheorem{corollary}{Corollary}[section]
\newtheorem{lemma}[corollary]{Lemma}
\newtheorem{proposition}[corollary]{Proposition}
\newtheorem{theorem}[corollary]{Theorem}

\theoremstyle{definition}
\newtheorem{definition}[corollary]{Definition}

\theoremstyle{remark}
\newtheorem{example}[corollary]{Example}
\newtheorem{remark}[corollary]{Remark}

\numberwithin{equation}{section}

\title[Critical growth problems for the logarithmic $p$-Laplacian]
{Critical growth problems for the\\ logarithmic $p$-Laplacian}

\author{Rakesh Arora}
\address{Department of Mathematical Sciences, Indian Institute of Technology (IIT-BHU), Varanasi, Uttar Pradesh 221005, India}
\email{rakesh.mat@iitbhu.ac.in}

\author{Tuhina Mukherjee}
\address{Department of Mathematics, Indian Institute of Technology Jodhpur, Jodhpur, Rajasthan 342030, India}
\email{tuhina@iitj.ac.in}

\author{Kanishka Perera}
\address{Department of Mathematics, Florida Institute of Technology, Melbourne, FL 32901, USA}
\email{kperera@fit.edu}


\begin{document}

\begin{abstract}
We study the Dirichlet problem
\[
L_{\Delta_p} u = f(x,u) + \mu\, h(u)\halfthin \lplus |u| - \alpha\, h(u)\halfthin \lminus |u| \hquad \text{in } \Omega, \quad u = 0 \hquad \text{in } \R^N \setminus \Omega
\]
for the logarithmic $p$-Laplacian $L_{\Delta_p}$ in a bounded domain $\Omega \subset \R^N$, where $h(t) = |t|^{p-2}\, t$, $p>1$, $0 \le \alpha \le \mu$, and $f$ has subcritical growth. The nonlinearity $h(u)\halfthin \ln |u|$ is of critical growth for $L_{\Delta_p}$. The energy space is embedded in the associated Orlicz space continuously but not compactly, and the relevant threshold is the reciprocal of the sharp constant $N/p^2$ in the $p$-logarithmic Sobolev inequality.

The two parameters separate the two difficulties. The coefficient $\mu$ of the
logarithm at infinity governs {\em compactness}. Under a minimal set of hypotheses
on $f$ that allows $f \equiv 0$, and for every $\mu \in (0,p^2/N)$ and every
$\alpha$, the variational functional satisfies the Palais-Smale condition at
{\em every} level, in spite of the lack of compactness. At the borderline
$\mu = p^2/N$ this fails, and fails in a way that leaves no room for a local
substitute. The concentrating profiles responsible carry zero energy, so that no analogue of the Brezis-Nirenberg threshold exists.

The coefficient $\alpha$ of the logarithm at the origin governs the {\em geometry}
there. For $\alpha > 0$ the origin is a strict local minimizer of the energy functional whenever the primitive $F$ is bounded above by a multiple of $|t|^p$ near the origin (this fails for $\mu > p^2/N$, so the threshold is optimal here as well). The problem then has a mountain pass solution of positive energy, with no symmetry
hypothesis, no condition relating $f$ to the spectrum of $L_{\Delta_p}$, and no
recourse to the Nehari manifold. When $f$ is odd we obtain in addition an unbounded
sequence of solutions whose energies increase to $+ \infty$, by means of Benci's
pseudo-index relative to the $\Z_2$-cohomological index of Fadell and Rabinowitz.

We also establish $L^\infty$ bounds for solutions of critical growth problems when $\mu \in (0,p^2/N)$ and $p > 1$, a result of independent interest.
\end{abstract}

\maketitle

\begin{center}
\begin{minipage}{12cm}
\footnotesize \tableofcontents
\end{minipage}
\end{center}

\section{Introduction}

For $p \in (1,\infty)$, $N \ge 1$, and $s \in (0,1)$, the fractional $p$-Laplacian
$(- \Delta_p)^s$ is defined on suitably regular functions by
\[
(- \Delta_p)^s\, u(x) = C_{N,s,p} \text{ P.V.} \int_{\R^N} \frac{|u(x) - u(y)|^{p-2}\, (u(x) - u(y))}{|x - y|^{N+sp}}\, dy,
\]
with $C_{N,s,p}$ normalized so that $(- \Delta_p)^s \to \id$ as $s \to 0^+$ and
$(- \Delta_p)^s \to - \Delta_p$ as $s \to 1^-$ on smooth compactly supported
functions. The {\em logarithmic $p$-Laplacian} is the formal derivative
\[
L_{\Delta_p} u := \restr{\frac{d}{ds}\, (- \Delta_p)^s\, u}{s = 0^+},
\]
introduced and studied by Dyda, Jarohs, and Sk \cite{MR5039463}. For $p = 2$ it
reduces to the logarithmic Laplacian of Chen and Weth
\cite{MR3995092}, which arises in the small-order asymptotics of
fractional problems. It is a nonlocal operator of logarithmic order, and its
natural energy space $\X$ (see Section \ref{sec:prelim}) is embedded compactly in
$L^p(\Omega)$ but only {\em continuously} in the Orlicz space $L^\varphi(\Omega)$
generated by
\begin{equation} \label{orlicz}
\varphi(t) = |t|^p \ln\halfthin (e + |t|)
\end{equation}
by the sharp embedding theorems of Arora, Giacomoni, Hajaiej, and Vaishnavi
\cite{AroGiaHajVai-2025}. Accordingly, a nonlinearity of growth
$|t|^{p-1} \ln |t|$ is {\em critical} for $L_{\Delta_p}$, exactly as
$|t|^{p^\ast - 1}$ is critical for the $p$-Laplacian, and the relevant threshold is
governed by the sharp constant $N/p^2$ in the $p$-logarithmic Sobolev inequality
\begin{equation} \label{logsob}
\frac{p^2}{N} \int_\Omega |u|^p\, \ln |u|\, dx \le \E(u,u) + \frac{p^2}{N} \pnorm{u}^p\halfthin \ln \pnorm{u} + k_0 \pnorm{u}^p \quad \forall u \in \X
\end{equation}
of \cite[Theorem 2.5]{AroGiaHajVai-2025}. Here $\E$ is the form associated with $L_{\Delta_p}$ (see Subsection \ref{subs:energy}), $\pnorm{\cdot}$ is the $L^p(\Omega)$ norm, and $k_0 = k_0(N,p)$ is a constant.

In this paper we study the Dirichlet problem
\begin{equation} \label{P}
\left\{\begin{aligned}
L_{\Delta_p} u & = f(x,u) + \gma(u) && \text{in } \Omega\\[7.5pt]
u & = 0 && \text{in } \R^N \setminus \Omega,
\end{aligned}\right.
\tag{$P$}
\end{equation}
where $\Omega \subset \R^N$ is a bounded domain with Lipschitz boundary, $f : \Omega \times \R \to \R$ is a Carath\'eodory function whose growth at infinity is subcritical with respect to $h(t)\halfthin \ln |t|$, where $h(t) = |t|^{p-2}\, t$, and the critical nonlinearity is
\begin{equation} \label{g}
\gma(t) = \mu\, h(t)\halfthin \lplus |t| - \alpha\, h(t)\halfthin \lminus |t|,
\quad 0 \le \alpha \le \mu,
\end{equation}
$\lplus$ and $\lminus$ denoting the positive and negative parts of $\ln$. So
\[
\gma(t) = \mu\, h(t)\halfthin \ln |t| \hquad \text{for } |t| \ge 1, \qquad \gma(t) = \alpha\, h(t)\halfthin \ln |t| \hquad \text{for } |t| < 1
\]
({\em $\mu$ is the logarithmic coefficient at infinity and $\alpha$ is the one at the
origin}). The two endpoints
\[
g_{\mu,\mu}(t) = \mu\, h(t)\halfthin \ln |t|, \qquad g_{\mu,0}(t) = \mu\, h(t)\halfthin \lplus |t|
\]
are the two problems one would consider first, and the point of carrying $\alpha$ is that these two differ in a way that is invisible to compactness but decisive for the geometry at the origin (see \S \ref{subsec:two-parameters}). The precise hypotheses on $f$, \ref{f1}--\ref{f5} below, are considerably weaker than those of \cite{AroGiaHajVai-2025}. Writing $F(x,t) = \int_0^t f(x,\tau)\, d\tau$ and $\Gma(t) = \int_0^t \gma(\tau)\, d\tau$, the variational functional associated with \eqref{P} is
\begin{equation} \label{functional}
\Phi(u) = \frac{1}{p}\, \E(u,u) - \int_\Omega F(x,u)\, dx - \int_\Omega \Gma(u)\, dx, \quad u \in \X.
\end{equation}

\subsection*{Compactness}

Existence of a nontrivial least energy solution of \eqref{P} was obtained in \cite[Theorem 2.12]{AroGiaHajVai-2025} by the Nehari manifold method, under two further hypotheses, $(g_4)$ and $(g_5)$ there, whose role is to make the Nehari manifold a $C^1$-manifold. The reason for taking that route is the failure of compactness recorded above. Since $\X \hookrightarrow L^\varphi(\Omega)$ is not compact, there is no evident reason why $\Phi$ should satisfy any compactness condition on the whole space, and one is forced to work on a constraint. Our first result shows that this obstruction is only apparent.

Compactness requires remarkably little of $f$. Throughout the paper $f$ is assumed
to satisfy
\begin{properties}{f}
\item \label{f1} $f \in L^\infty(\Omega \times K)$ for every compact $K \incl \R$,
\item \label{f2} $\displaystyle \lim_{|t| \to \infty}\, \frac{f(x,t)}{h(t)\halfthin \ln |t|} = 0$ uniformly in $\Omega$,
\item \label{f3} there exist $\delta < \mu$ and $c_0 \ge 0$ such that
    \[
    tf(x,t) - pF(x,t) \ge - \frac{\delta}{p}\, |t|^p - c_0 \quad \forall t \in \R,\, \text{a.e.\! } x \in \Omega.
    \]
\end{properties}
Thus \ref{f2} says that the growth of $f$ at infinity is {\em subcritical} with respect to the critical growth $h(t)\halfthin \ln |t|$ carried by $\gma$, and \ref{f3} is an Ambrosetti-Rabinowitz type condition. Neither involves $\alpha$. Compactness is governed by the behaviour at infinity alone, and Theorem \ref{thm:PS} below holds for every $\alpha \in [0,\mu]$. Nothing at all is assumed about the behaviour of $F$ at the origin, and nothing relates $f$ to the spectrum of $L_{\Delta_p}$. Both $f \equiv 0$ and $f(x,t) = \lambda\, h(t),\, \lambda \in \R$ are admissible in the spirit of \cite{AroGiaHajVai-2025}, so the purely critical problem is included.

\begin{theorem} \label{thm:PS}
Let $\Omega \subset \R^N$ be a bounded Lipschitz domain, let $p \in (1,\infty)$, let $0 < \mu < p^2/N$, let $0 \le \alpha \le \mu$, and let $f$ satisfy \ref{f1}--\ref{f3}. Then $\Phi$ satisfies the {\em \PS{c}} condition for all $c \in \R$.
\end{theorem}

Two mechanisms are at work in the proof, which is in Section \ref{sec:PS}. First, there is a Brezis-Lieb type splitting. Along a Palais-Smale sequence $u_j \wto u$ with $w_j := u_j - u$, both the energy form and the critical part of the nonlinearity split additively,
\[
\E(u_j,u_j) = \E(u,u) + \half \norm{w_j}^p + \o(1),
\]
\[
\int_\Omega |u_j|^p \ln |u_j|\, dx = \int_\Omega |u|^p \ln |u|\, dx
+ \int_\Omega |w_j|^p \ln |w_j|\, dx + \o(1),
\]
the second of which we obtain from a scaling inequality for the Orlicz function
\eqref{orlicz} that requires neither convexity nor any restriction on $p$ (Lemmas
\ref{lem:orlicz} and \ref{lem:BL}). Second, $\pnorm{w_j} \to 0$ by the compactness
of $\X \hookrightarrow L^p(\Omega)$, so the vanishing part $w_j$ may be fed into
\eqref{logsob} with the term $\pnorm{w_j}^p\halfthin \ln \pnorm{w_j}$ discarded, and the
sharp constant then yields $(1 - \mu N/p^2) \norm{w_j}^p \le \o(1)$.

The restriction $\mu < p^2/N$ is optimal since, by Remark \ref{rem:sharp} $(iii)$, Palais-Smale sequences cease to be bounded for $\mu > p^2/N$. Our second result settles the borderline value itself for the model problem $f \equiv 0$. It says that compactness fails there, and fails in a way that leaves no room for a local substitute. The concentrating profiles that destroy it carry {\em zero energy}, so that, in contrast with the fractional Laplacian (see \cite{Servadei-Valdinoci-2015,Servadei-Valdinoci-2013-1}), no analogue of the Brezis-Nirenberg threshold exists. For $p = 2$, Sen \cite{Sen} has shown that for $\mu > 4/N$ the model problem has no nontrivial bounded weak solution in strictly star-shaped domains (see Remark \ref{rem:sen}).

\begin{theorem} \label{thm:borderline}
Let $\mu = p^2/N$, $\alpha = \mu$, and $f \equiv 0$, so that $\gma(u) = \mu\, h(u)\halfthin \ln |u|$.
\begin{enumroman}
\item If $B \incl \Omega$ is a ball centred at the origin and $u \in C^\infty_c(B) \setminus \set{0}$, the concentrating family
    \begin{equation} \label{bubble}
    u_k(x) = \left(\frac{k^N}{\ln k}\right)^{1/p} u(kx), \quad k \ge 2
    \end{equation}
    satisfies $\Phi(u_k) \to 0$, $\norm[\X^\ast]{\Phi'(u_k)} \to 0$, and $u_k \wto 0$ in $\X$, while $\norm{u_k}^p \to 2p \pnorm{u}^p > 0$, so it is a Palais-Smale sequence at the level $0$ with no convergent subsequence. Hence $\Phi$ does not satisfy the {\em \PS{0}} condition.
\item If $\seq{u_j}$ is a bounded Palais-Smale sequence at a level $c$ and $u_j \wto u$ in $\X$, then $\Phi'(u) = 0$ and $c = \Phi(u)$. In particular, if $c$ is not a critical value of $\Phi$, then $\Phi$ has no bounded Palais-Smale sequence at the level $c$.
\end{enumroman}
\end{theorem}

Part $(ii)$ is the precise sense in which there is no threshold. In the
power-critical case a concentrating profile contributes a fixed positive quantum of
energy, and the local Palais-Smale condition holds below that quantum. Here the
profile contributes nothing, so compactness can be lost only {\em at} critical
values, and the loss is invisible in the energy. A pleasant consequence, recorded
in Section \ref{subsec:survives} $(ii)$, is that at the borderline the sole
obstruction to everything in this paper is the boundedness of Palais-Smale
sequences. Theorem \ref{thm:borderline} is proved in Section \ref{sec:border},
which also explains why that boundedness is not accessible from \eqref{logsob}, and
what we believe should replace it.

\subsection*{An \texorpdfstring{$L^\infty$}{L\textasciicircum\textinfty} bound}

The technical core of the paper is the next result, which seems to be the first
$L^\infty$ bound for a critical growth problem driven by $L_{\Delta_p}$ with $p \ne 2$. Dyda, Jarohs, and Sk \cite[Theorem 6.7]{MR5039463} prove boundedness for right-hand
sides of growth $A + B\, |u|^{p-1}$, Arora, Giacomoni, Hajaiej, and Vaishnavi
\cite[Theorem 2.13]{AroGiaHajVai-2025} for $\mu < 0$, where the logarithmic term
is absorbing. In the linear case $p = 2$, Arora and Jarohs \cite[Corollary 1.4]{Arora-Jarohs-2026} prove boundedness of solutions in the critical regime $\mu \in (0,4/N)$ without any iteration scheme. In the nonlinear critical regime $p \ne 2$, $\mu > 0$, no bound was available. Since $\gma(t) = \mu\, h(t)\halfthin \ln |t|$ for $|t| \ge 1$ whatever $\alpha$ is, the
hypothesis below covers every solution of \eqref{P}. Set
\[
\theta := 1 - \frac{\mu N}{p^2} \in (0,1), \qquad \mathcal N_u := \pnorm{u} + \pnorm[p-1]{u} + \pnorm[1]{u}.
\]

\begin{theorem} \label{thm:Linfty}
Let $0 < \mu < p^2/N$, let $B \ge 0$, and let $u \in \X$ satisfy
\begin{equation} \label{A}
\E(u,v) \le \int_\Omega \left(B\, |u|^{p-1} + \mu\, |u|^{p-1} \lplus |u|\right) v\, dx
\end{equation}
for all $v \in \X$ with $v \ge 0$. Then
\begin{enumroman}
\item $\displaystyle \int_\Omega (u^+)^p\, (\lplus u^+)^m\, dx < \infty$ for all $m \ge 0$,
\item $u^+ \in L^\infty(\Omega)$ and there is a constant $C = C(N,p,\mu,B,\Omega) > 0$ such that
    \[
    \|u^+\|_{L^\infty(\Omega)} \le C \max \bgset{\mathcal N_u,\mathcal N_u^{1/\theta}}.
    \]
\end{enumroman}
In particular, $\norm[\infty]{u^+} \to 0$ as $\pnorm{u} \to 0$, uniformly over the class of $u$ satisfying \eqref{A} with fixed $B$ and $\mu$.
\end{theorem}

Both the proof and the conclusion degenerate exactly at the criticality threshold. Indeed, if $L_{\Delta_p} u = \mu\, h(u)\halfthin \ln |u|$ and $u_r = r^{-N/p}\, u(\cdot/r)$, then the identity
\[
\E(u_r,v_r) = \E(u,v) - p\, (\ln r) \int_\Omega h(u)\, v\, dx
\]
of \cite{MR5039463} shows that for all $w \in \X$,
\begin{equation} \label{scaling-inv}
\E(u_r,w) - \mu \int_\Omega h(u_r)\halfthin \ln |u_r|\, w\, dx = \left(\frac{\mu N}{p} - p\right) \ln r \int_\Omega h(u_r)\, w\, dx,
\end{equation}
so $u_r$ solves the same equation precisely when $\mu = p^2/N$, and $u \mapsto u_r$ preserves $\pnorm{u}$ while multiplying $\norm[\infty]{u}$ by $r^{-N/p}$. Theorem \ref{thm:Linfty} is a quantitative form of the statement that, below the threshold, the dilation breaks the equation in the direction that penalizes concentration.

\subsection*{The spectral case \texorpdfstring{$\alpha = 0$}{alpha = 0}}

When $\alpha = 0$ the gain $\alpha \pnorm{u}^p\halfthin \ln\halfthin (1/\pnorm{u})$ disappears, the origin is no longer a local minimizer, and the geometry there is determined instead by the spectrum of $L_{\Delta_p}$. We therefore separate the $p$-linear part of the perturbation and study
\begin{equation} \label{Plam}
\left\{\begin{aligned}
L_{\Delta_p} u & = \lambda\, h(u) + f(x,u) + \mu\, h(u)\halfthin \lplus |u| && \text{in } \Omega\\[7.5pt]
u & = 0 && \text{in } \R^N \setminus \Omega,
\end{aligned}\right.
\tag{$P_\lambda$}
\end{equation}
where $\lambda \in \R$ and the remainder $f$ satisfies \ref{f1}--\ref{f3} and
\begin{properties}{f}
\setcounter{enumi}{3}
\item \label{f4} $\displaystyle \lim_{t \to 0}\, \frac{f(x,t)}{h(t)} = 0$ uniformly in $\Omega$.
\end{properties}
Note that Theorem \ref{thm:PS} applies to the functional
\begin{equation} \label{functional-lam}
\Phi_\lambda(u) = \frac{1}{p}\, \E(u,u) - \frac{\lambda}{p} \pnorm{u}^p - \int_\Omega F(x,u)\, dx - \mu \int_\Omega G^+(u)\, dx, \quad u \in \X
\end{equation}
associated with problem \eqref{Plam} also (see \eqref{Gpieces} and \eqref{Gsplit}). We denote by $\seq{\lambda_k}$ the unbounded
sequence of eigenvalues of the limit problem
\begin{equation} \label{e-value-prob}
\left\{\begin{aligned}
L_{\Delta_p} u & = \lambda\, h(u) && \text{in } \Omega\\[7.5pt]
u & = 0 && \text{in } \R^N \setminus \Omega
\end{aligned}\right.
\end{equation}
constructed from the $\Z_2$-cohomological index of Fadell and Rabinowitz \cite{MR0478189} in \cite[Theorem 4.6]{ArHaPe} (see \S \ref{subsec:eigen}). With Theorems \ref{thm:PS} and \ref{thm:Linfty} in hand, we can compute the critical groups $C^q(\Phi_\lambda,0)$ of $\Phi_\lambda$ at the origin (see \S \ref{subsec:morse}).

\begin{theorem} \label{thm:origin}
Let $\Omega \subset \R^N$ be a bounded Lipschitz domain, let $p \in (1,\infty)$, let $0 < \mu < p^2/N$, and let $f$ satisfy \ref{f1}--\ref{f4}. Assume that the origin is an isolated critical point of $\Phi_\lambda$.
\begin{enumroman}
\item If $\lambda < \lambda_1$, then $C^q(\Phi_\lambda,0) \isom \delta_{q0}\, \Z_2$ for all $q \ge 0$, where $\delta$ is the Kronecker delta.
\item If $\lambda_k < \lambda < \lambda_{k+1}$ for some $k \ge 1$, then $C^k(\Phi_\lambda,0) \ne 0$.
\end{enumroman}
\end{theorem}

Part $(ii)$ holds on the {\em full} spectral interval. This is worth emphasizing since the direct estimate, which charges the whole of $\int_\Omega |u|^p \lplus |u|\, dx$ against $\E(u,u)$ at the critical rate $N/p^2$, produces only the shorter interval $(\lambda_k,\lambda^\mu_{k+1})$, where
\begin{equation} \label{shifted}
\lambda^\mu_{k+1} := \lambda_{k+1} - \frac{\mu N}{p^2}\, (\lambda_{k+1} - \lambda_1) < \lambda_{k+1}
\end{equation}
whenever $\lambda_1 < \lambda_{k+1}$ (see Remark \ref{rem:gap}). The mechanism that closes the gap is a perturbation argument introduced by Degiovanni, Lancelotti, and the third author in \cite{MR2661274} for the $p$-Laplacian. One deforms the nonlinearity to one supported in $\set{|t| \le \delta}$ and invokes the homotopy invariance of critical groups. In the present setting the deformation does more than it does there (by \eqref{g} the critical nonlinearity vanishes identically on $[-1,1]$ when $\alpha = 0$, so that any $\delta < 1$ removes it {\em altogether}), and Theorem \ref{thm:Linfty} is exactly what is needed to guarantee that the deformation creates no small nontrivial critical points. Finally, the critical groups at infinity vanish (see Lemma \ref{lem:sublevel}), and combining this with Theorem \ref{thm:origin} gives a nontrivial solution.

\begin{theorem} \label{thm:exist0}
Let $\Omega \subset \R^N$ be a bounded Lipschitz domain, let $p \in (1,\infty)$, let $0 < \mu < p^2/N$, and let $f$ satisfy \ref{f1}--\ref{f4}. Assume that $\lambda < \lambda_1$ or $\lambda_k < \lambda < \lambda_{k+1}$ for some $k \ge 1$. Then problem \eqref{Plam} has a nontrivial weak solution $u$ with $\Phi_\lambda(u) \ge a_0$, where $a_0 = - \vol{\Omega} (c_0 + \mu/p)/p \le 0$ is the constant in Lemma \ref{lem:H} with $\alpha = 0$.
\end{theorem}

In particular, we have the following corollary when $f \equiv 0$.

\begin{corollary} \label{cor:model0}
Let $\Omega \subset \R^N$ be a bounded Lipschitz domain, let $p \in (1,\infty)$, and let $0 < \mu < p^2/N$. If $\lambda \in \R \setminus \set{\lambda_k : k \ge 1}$, then the problem
\[
\left\{\begin{aligned}
L_{\Delta_p} u & = \lambda\, h(u) + \mu\, h(u)\halfthin \lplus |u| && \text{in } \Omega\\[7.5pt]
u & = 0 && \text{in } \R^N \setminus \Omega
\end{aligned}\right.
\]
has a nontrivial weak solution.
\end{corollary}

Theorem \ref{thm:exist0} requires no global sign condition on $F$. This should be contrasted with the corresponding subcritical result \cite[Theorem 6.12]{ArHaPe}, which is obtained from a linking theorem and therefore needs $F(t) \ge (\widetilde{\lambda}/p) |t|^p$ for all $t$ and some $\widetilde{\lambda} \in (\lambda_k,\lambda]$ in order to make the functional nonpositive on the whole of a linking set that extends to infinity. Here the argument is local at the origin and global only through the Palais-Smale condition and the structure of the sublevel sets at $- \infty$, both of which are available by virtue of Theorem \ref{thm:PS}.

\subsection*{Existence and multiplicity}

Let $0 < \mu < p^2/N$ and $0 < \alpha \le \mu$. The results beyond compactness depend on the behaviour of $F$ at the origin, through the one-sided $p$-homogeneous bound
\begin{properties}{f}
\setcounter{enumi}{4}
\item \label{f5} $\displaystyle \limsup_{t \to 0}\, \frac{pF(x,t)}{|t|^p} \le C_f < \infty$ uniformly in $\Omega$.
\end{properties}
No limit and no lower bound are required. Both model nonlinearities $f \equiv 0$ and $f(x,t) = \lambda\, h(t),\, \lambda \in \R$ satisfy \ref{f5}, with $C_f = 0$ and $C_f = \lambda^+$, respectively. This condition implies that the origin is a strict local minimizer of $\Phi$.

\begin{proposition} \label{thm:min}
Let $\Omega \subset \R^N$ be a bounded Lipschitz domain, let $p \in (1,\infty)$, let $0 < \mu < p^2/N$, let $0 < \alpha \le \mu$, and let $f$ satisfy \ref{f1}, \ref{f2}, and \ref{f5}. Then there exist $\rho, \beta > 0$ such that
\begin{equation} \label{min}
\norm{u} \le \rho \implies \Phi(u) \ge \beta \norm{u}^p.
\end{equation}
\end{proposition}

The mechanism is that
\[
\frac{\Gma(t)}{|t|^p} = \frac{\alpha}{p^2}\, (p \ln |t| - 1) \to - \infty \hquad \text{as } t \to 0
\]
whenever $\alpha > 0$, so the critical nonlinearity of \eqref{P} is {\em logarithmically $p$-sublinear at the origin} and works in our favour there. This is the whole role of $\alpha$, and it is why the case $\alpha = 0$ (in which the gain is absent and the spectrum of $L_{\Delta_p}$ decides instead) is excluded here and treated in Section \ref{sec:origin}. Quantitatively, the gain is the term $\frac{p^2}{N} \pnorm{u}^p\halfthin \ln \pnorm{u}$ on the right-hand side of \eqref{logsob}, which is usually discarded. It contributes $\alpha \pnorm{u}^p\halfthin \ln\halfthin (1/\pnorm{u})$, which overwhelms any fixed multiple of $\pnorm{u}^p$ as $\pnorm{u} \to 0$. The threshold $p^2/N$ is optimal here also since, by Remark \ref{rem:sharp} $(i)$, for $\mu > p^2/N$ and $f(x,t) = \lambda\, h(t)$, the origin is {\em not} a local minimizer of $\Phi$ for any $\lambda \in \R$.

Combining Theorem \ref{thm:PS} and Proposition \ref{thm:min} with the behaviour of $\Phi$ along rays gives a nontrivial solution by the mountain pass theorem. Let $\rho$ be as in Proposition \ref{thm:min}, fix $u_1 \in \X$ with $\norm{u_1} > \rho$ and $\Phi(u_1) \le 0$ (such a $u_1$ exists by Lemma \ref{lem:infinity} $(ii)$), let
\[
\Gamma_0 = \set{\gamma \in C([0,1],\X) : \gamma(0) = 0,\, \gamma(1) = u_1},
\]
and let
\begin{equation} \label{mp-level}
c := \inf_{\gamma \in \Gamma_0}\, \max_{t \in [0,1]}\, \Phi(\gamma(t))
\end{equation}
be the associated mountain pass level.

\begin{theorem} \label{thm:exist}
Let $\Omega \subset \R^N$ be a bounded Lipschitz domain, let $p \in (1,\infty)$, let $0 < \mu < p^2/N$, let $0 < \alpha \le \mu$, and let $f$ satisfy \ref{f1}, \ref{f2}, and \ref{f5}. Then problem \eqref{P} has a nontrivial weak solution $u$ with $\Phi(u) = c \ge \beta \rho^p > 0$.
\end{theorem}

This improves \cite[Theorem 2.12]{AroGiaHajVai-2025} on the model nonlinearity in
three ways. The hypotheses $(g_4)$ and $(g_5)$ there are not needed, no constraint
manifold is used, and the solution is located at an identified minimax level.
When $f$ is odd we obtain multiplicity, by means of Benci's pseudo-index
\cite{MR675067} relative to the $\Z_2$-cohomological index of Fadell and
Rabinowitz \cite{MR0478189}, in the form developed in
\cite[\S 3.13]{MR2640827}. The argument makes essential use of the piercing
property of that index, which the Krasnoselskii genus lacks. We emphasize
that the only topological input is the index of a sphere in a finite dimensional
subspace, and that it is the global compactness of Theorem \ref{thm:PS} that allows
the pseudo-index to be taken relative to the whole half-space $\set{\Phi > 0}$
with no compactness threshold (see Theorem \ref{abs-mult}).

\begin{theorem} \label{thm:mult}
Let $\Omega \subset \R^N$ be a bounded Lipschitz domain, let $p \in (1,\infty)$, let $0 < \mu < p^2/N$, let $0 < \alpha \le \mu$, and let $f$ satisfy \ref{f1}, \ref{f2}, and \ref{f5}. Assume, in addition, that $f(x,\cdot)$ is odd for a.e.\! $x \in \Omega$. Then problem \eqref{P} has a sequence $\seq{\pm u_j}$ of pairs of nontrivial weak solutions with $0 < \Phi(u_j) \nearrow + \infty$ and $\norm{u_j} \to \infty$.
\end{theorem}

In particular, we have the following corollary.

\begin{corollary} \label{cor:model}
Let $\Omega \subset \R^N$ be a bounded Lipschitz domain, let $p \in (1,\infty)$, let $0 < \mu < p^2/N$, let $0 < \alpha \le \mu$, and let $\lambda \in \R$. Then each of the problems
\[
\left\{\begin{aligned}
L_{\Delta_p} u & = \gma(u) && \text{in } \Omega\\[7.5pt]
u & = 0 && \text{in } \R^N \setminus \Omega
\end{aligned}\right.
\]
and
\[
\left\{\begin{aligned}
L_{\Delta_p} u & = \lambda\, h(u) + \gma(u) && \text{in } \Omega\\[7.5pt]
u & = 0 && \text{in } \R^N \setminus \Omega
\end{aligned}\right.
\]
has a sequence $\seq{\pm u_j}$ of pairs of nontrivial weak solutions with $0 < \Phi(u_j) \nearrow + \infty$ and $\norm{u_j} \to \infty$.
\end{corollary}

For other contributions on problems involving the logarithmic Laplacian and the logarithmic $p$-Laplacian, such as eigenvalue problems, regularity, existence and uniqueness, and small order asymptotics of fractional problems, we refer to \cite{Angeles-Saldana-2023,AGV25,Arora-Mukherjee,ATV26, AV26, Lara-Saldana-2022,Santamaria-Rios-Saldana-2024,Santamaria-Saldana-2022,Jarohs-Saldana-Weth-2020,JSW25,Sen} and the references therein.

{\bf Outline.} Section \ref{sec:prelim} fixes the variational framework, collects what we use from \cite{AroGiaHajVai-2025}, and develops the few facts about the critical Orlicz function \eqref{orlicz} that we need. Section \ref{sec:problem} derives the elementary estimates that \ref{f1}--\ref{f5} yield. Section \ref{sec:log} contains the two consequences of \eqref{logsob} on which everything rests, together with the concentrating family \eqref{bubble} that shows the constant $N/p^2$ is sharp. Sections \ref{sec:PS} and \ref{sec:border} are devoted to compactness and prove Theorems \ref{thm:PS} and \ref{thm:borderline}. Section \ref{sec:geom} describes the geometry of $\Phi$ near the origin and proves Proposition \ref{thm:min}, and Sections \ref{sec:exist} and \ref{sec:mult} prove Theorems \ref{thm:exist} and \ref{thm:mult} and Corollary \ref{cor:model}. Sections \ref{sec:origin} and \ref{sec:exist0} treat the remaining case $\alpha = 0$ and prove Theorems \ref{thm:origin} and \ref{thm:exist0}, and Appendix \ref{sec:Linfty} proves Theorem \ref{thm:Linfty}.

\section{Preliminaries} \label{sec:prelim}

\subsection{The energy space and the form \texorpdfstring{$\mathcal{E}$}{E}} \label{subs:energy}

Let $\Omega \subset \R^N$ be a bounded domain. Following \cite{MR5039463}, let
\[
\X = \set{u \in L^p(\R^N) : \norm{u} < \infty,\, u = 0 \text{ in } \R^N \setminus \Omega},
\]
where
\[
\norm{u}^p = C_{N,\halfthin p} \iint\limits_{\substack{x, y \in \R^N\\[1pt] |x - y| \le 1}} \frac{|u(x) - u(y)|^p}{|x - y|^N}\, dydx,
\]
which is a separable and uniformly convex, hence reflexive, Banach space endowed with the norm $(\norm{\cdot}^p + \pnorm{\cdot}^p)^{1/p}$. This norm is equivalent to $\norm{\cdot}$ on $\X$ since $\Omega$ is bounded, and we use $\norm{\cdot}$ throughout. The embedding $\X \hookrightarrow L^p(\Omega)$ is compact by \cite[Lemma 3.1]{AroGiaHajVai-2025}, and we write $\pnorm{u} \le C_e \norm{u}$.

It is often convenient to read $\norm{\cdot}$ as an $L^p$ norm of difference quotients. Let
\begin{equation} \label{Sigma}
\Sigma = \set{(x,y) \in \R^N \times \R^N : |x - y| \le 1}, \qquad d\sigma = \frac{C_{N,\halfthin p}}{|x - y|^N}\, dydx
\end{equation}
and set $U(x,y) = u(x) - u(y)$ for $u \in \X$. Then $U \in L^p(\Sigma,d\sigma)$ and
\[
\norm{u}^p = \int_\Sigma |U|^p\, d\sigma.
\]

It is convenient to write the form $\E$ associated with $L_{\Delta_p}$ in terms of its kernels. Set
\[
k(z) = \frac{C_{N,\halfthin p}}{|z|^N}\, \chi_{\set{|z| \le 1}}(z), \qquad j(z) = \frac{C_{N,\halfthin p}}{|z|^N}\, \chi_{\set{|z| > 1}}(z)
\]
and, for a kernel $m \ge 0$ and $u, v \in \X$,
\begin{align*}
[u,v]_m & = \half \iint_{\R^N \times \R^N} h(u(x) - u(y))(v(x) - v(y))\, m(x - y)\, dxdy,\\[5pt]
[u]_m^p & = [u,u]_m.
\end{align*}
Then the form of \cite{MR5039463,AroGiaHajVai-2025} is
\begin{equation} \label{Esplit}
\E(u,v) = [u,v]_k + \mathcal F(u,v) + \rho_N(p) \int_{\R^N} h(u)\, v\, dx,
\end{equation}
where
\begin{equation} \label{Fkernel}
\mathcal F(u,v) = \iint_{\R^N \times \R^N} [h(u(x) - u(y)) - h(u(x))]\, v(x)\, j(x - y)\, dydx
\end{equation}
and $\rho_N(p)$ is a constant. For $\delta \in (0,1)$, we split $k = k_\delta + q_\delta$, where
\[
k_\delta = k\, \chi_{\set{|z| \le \delta}}, \qquad q_\delta = k\, \chi_{\set{\delta < |z| \le 1}}.
\]
We will repeatedly use the normalization $C_{N,\halfthin p}\, \omega_N = p$ of \cite{MR5039463}, where $\omega_N$ is the area of the unit sphere in $\R^N$, which gives
\begin{equation} \label{qnorms}
\Lambda(\delta) := \norm[L^1(\R^N)]{q_\delta} = p\halfthin \ln \delta^{-1}
\end{equation}
and
\begin{equation} \label{qnormsr}
\norm[L^r(\R^N)]{q_\delta} \le \kappa_r\halfthin \delta^{-N/r'}, \qquad \kappa_r = C_{N,\halfthin p} \left[\frac{\omega_N}{N\halfthin (r - 1)}\right]^{1/r}, \qquad r' = \frac{r}{r - 1}
\end{equation}
for $r \in (1,\infty)$. Since $\int_{\R^N} q_\delta(x - y)\, dy = \Lambda(\delta)$ and $h(u(x) - u(y))$ is antisymmetric,
\begin{equation} \label{split-delta}
[u,v]_{q_\delta} = \Lambda(\delta) \int_{\R^N} h(u)\, v\, dx + \mathcal R_\delta(u,v),
\end{equation}
where
\[
\mathcal R_\delta(u,v) = \iint_{\R^N \times \R^N} [h(u(x) - u(y)) - h(u(x))]\, v(x)\, q_\delta(x - y)\, dydx,
\]
so that \eqref{Esplit} becomes
\begin{equation} \label{master-split}
\E(u,v) = [u,v]_{k_\delta} + (\Lambda(\delta) + \rho_N(p)) \int_\Omega h(u)\, v\, dx + \mathcal R_\delta(u,v) + \mathcal F(u,v).
\end{equation}
{\em The point of \eqref{master-split} is that $\E$ contains a zeroth-order term whose coefficient $\Lambda(\delta)$ may be made arbitrarily large}, at the price of the growth of $\norm[L^r]{q_\delta}$ in \eqref{qnormsr}. This is the mechanism behind the $L^\infty$ bound of \cite[Theorem 6.7]{MR5039463}, and it is what we exploit in Appendix \ref{sec:Linfty}. We shall also use the elementary inequality
\begin{equation} \label{elementary}
\abs{h(a) - h(a-b)} \le \mathcal D_p(a,b) := \begin{cases}
c_p\, |b|^{p-1} & \text{if } 1 < p \le 2,\\[5pt]
(p - 1)(|b|^{p-1} + |b|\, |a|^{p-2}) & \text{if } p > 2
\end{cases}
\end{equation}
for some $c_p > 0$ (see \cite[Lemma 2.1]{MR5039463}).

The potential operator $\Ap \in C(\X,\X^\ast)$ associated with $L_{\Delta_p}$ is given by
\[
\dualp{\Ap[u]}{v} = \E(u,v), \quad u, v \in \X,
\]
with potential
\begin{equation} \label{Ip}
I_p(u) = \frac{1}{p}\, \E(u,u), \quad u \in \X.
\end{equation}
We split it along \eqref{Esplit} as $\Ap = \Ap' + \Ap''$, where
\[
(\Ap'u,v) = [u,v]_k, \qquad (\Ap''u,v) = \mathcal F(u,v) + \rho_N(p) \int_{\R^N} h(u)\, v\, dx,
\]
so that
\begin{equation} \label{Aprime}
(\Ap'u,u) = \half \norm{u}^p.
\end{equation}
We shall use the following three facts. First,
\begin{equation} \label{Asecond}
\abs{(\Ap''u,v)} \le C \pnorm{u}^{p-1} \pnorm{v} \quad \forall u, v \in \X
\end{equation}
for some constant $C > 0$ (see \cite[Lemma 3.3]{AroGiaHajVai-2025}). Second, as a consequence of \eqref{Aprime} and \eqref{Asecond},
\begin{equation} \label{E-vs-norm}
\abs{\E(u,u) - \tfrac{1}{2} \norm{u}^p} \le C_\E \pnorm{u}^p \quad \forall u \in \X
\end{equation}
for some constant $C_\E > 0$. Third, $\E$ is $p$-homogeneous in the sense that $\E(tu,tu) = |t|^p\, \E(u,u)$ for all $t \in \R$.

We say that $u \in \X$ is a {\em weak solution} of \eqref{P} if
\[
\E(u,v) = \int_\Omega [f(x,u) + \gma(u)]\, v\, dx \quad \forall v \in \X.
\]
By \cite[Lemma 4.3]{AroGiaHajVai-2025}, the functional $\Phi$ in \eqref{functional} is of class $C^1$ with
\begin{equation} \label{derivative}
\dualp{\Phi'(u)}{v} = \E(u,v) - \int_\Omega f(x,u)\, v\, dx - \int_\Omega \gma(u)\, v\, dx, \quad u, v \in \X,
\end{equation}
so weak solutions are exactly the critical points of $\Phi$.

\subsection{The critical Orlicz function} \label{subsec:orlicz}

Let $\varphi$ be as in \eqref{orlicz}. Then $\varphi$ is even, $\varphi \in C^1(\R)$ with $\varphi(0) = \varphi'(0) = 0$, and $\varphi$ is strictly convex since
\[
\varphi''(t) = p\, (p - 1)\, t^{p-2} \ln\halfthin (e + t) + \frac{t^{p-1}}{e + t} \left(2p - \frac{t}{e + t}\right) > 0
\]
for $t > 0$. So $\varphi$ is an $N$-function. Let $\varphi^\ast(s) = \sup_{t \ge 0}\, (st - \varphi(t))$ for $s \ge 0$, extended evenly, be its conjugate, and let $L^\varphi(\Omega)$ and $L^{\varphi^\ast}(\Omega)$ be the corresponding Orlicz spaces with Luxemburg norms $\norm[\varphi]{\cdot}$ and $\norm[\varphi^\ast]{\cdot}$, respectively. We have the generalized H\"{o}lder inequality
\begin{equation} \label{holder}
\int_\Omega |uv|\, dx \le 2 \norm[\varphi]{u} \norm[\varphi^\ast]{v}
\end{equation}
(see \cite{MR3931352}). By \cite[Theorems 2.8 and 2.10]{AroGiaHajVai-2025}, the embedding $\X \hookrightarrow L^\varphi(\Omega)$ is continuous but {\em not} compact. We write $\norm[\varphi]{u} \le C_\varphi \norm{u}$ and assume $C_\varphi \ge 1$. Set
\begin{equation} \label{Lambda}
\Lambda(u) := \max \set{1,(C_\varphi \norm{u})^{p+1}}, \quad u \in \X.
\end{equation}

\begin{lemma} \label{lem:orlicz}
Let $\Omega \subset \R^N$ be a bounded Lipschitz domain and let $p \in (1,\infty)$.
\begin{enumroman}
\item For all $s \ge 1$ and $t \in \R$, $\varphi(st) \le s^{p+1}\, \varphi(t)$. In particular, $\varphi$ satisfies the $\Delta_2$-condition, $\int_\Omega \varphi(v)\, dx < \infty$ for all $v \in L^\varphi(\Omega)$, and $\norm[\varphi]{\cdot}$ is absolutely continuous (i.e., given $v \in L^\varphi(\Omega)$ and $\eta > 0$, there exists $\kappa > 0$ such that $\norm[L^\varphi(A)]{v} \le \eta$ for every measurable set $A \incl \Omega$ with $\vol{A} \le \kappa$).
\item For all $t \in \R$, $\varphi^\ast(|t|^{p-1} \lplus |t|) \le \varphi(t)$, where $\lplus \tau = \max \set{\ln \tau,0}$ for $\tau > 0$.
\item For all $u \in \X$,
    \[
    \int_\Omega \varphi(u)\, dx \le \Lambda(u), \qquad \norm[\varphi^\ast]{\psi(u)} \le \Lambda(u),
    \]
    where $\psi(u) = |u|^{p-1} \lplus |u|$.
\end{enumroman}
\end{lemma}

\begin{proof}
$(i)$ For $s \ge 1$ and $\tau \ge 0$, $\ln\halfthin (e + s \tau) \le s \ln\halfthin (e + \tau)$ and hence
\[
\varphi(st) = s^p\, |t|^p \ln\halfthin (e + s\, |t|) \le s^{p+1}\, \varphi(t).
\]
So
\begin{equation} \label{modular-scaling}
\varphi(t/\sigma) \le \max \bgset{1,\sigma^{-(p+1)}}\, \varphi(t), \qquad \varphi(t) \le \max \set{1,\sigma^{p+1}} \varphi(t/\sigma)
\end{equation}
for any $\sigma > 0$. Taking $\sigma = 1/2$ in the first inequality in \eqref{modular-scaling} gives the $\Delta_2$-condition. If $v \in L^\varphi(\Omega)$, then there exists $\sigma > \norm[\varphi]{v}$ such that $\int_\Omega \varphi(v/\sigma)\, dx \le 1$ by the definition of the Luxemburg norm, so $\int_\Omega \varphi(v)\, dx \le \max \set{1,\sigma^{p+1}} < \infty$ by the second inequality in \eqref{modular-scaling}. Given $\eta > 0$, the first inequality in \eqref{modular-scaling} then shows that $\varphi(v/\eta) \in L^1(\Omega)$, so there exists $\kappa > 0$ such that $\int_A \varphi(v/\eta)\, dx \le 1$ whenever $\vol{A} \le \kappa$ by the absolute continuity of the integral. So $\norm[L^\varphi(A)]{v} \le \eta$ whenever $\vol{A} \le \kappa$.

$(ii)$ For $t \ge 0$, $\varphi'(t) = p\halfthin t^{p-1} \ln\halfthin (e + t) + t^p/(e + t)$ and hence
\begin{equation} \label{phi'}
t\halfthin \varphi'(t) \le p\halfthin \varphi(t) + t^p \le (p + 1)\, \varphi(t).
\end{equation}
Since $\varphi'(t) \ge p\halfthin t^{p-1} \lplus t$, and $\varphi^\ast$ is nondecreasing on $[0,\infty)$ and convex with $\varphi^\ast(0) = 0$,
\begin{equation} \label{phi*-1}
\varphi^\ast\big(t^{p-1} \lplus t\big) \le \varphi^\ast\big(\varphi'(t)/p\big) \le \frac{1}{p}\, \varphi^\ast(\varphi'(t)).
\end{equation}
Since $\varphi$ is convex and differentiable,
\begin{equation} \label{phi*-2}
\varphi^\ast(\varphi'(t)) = t\halfthin \varphi'(t) - \varphi(t) \le p\halfthin \varphi(t)
\end{equation}
by \eqref{phi'}. Combining \eqref{phi*-1} and \eqref{phi*-2} gives the conclusion for $t \ge 0$, and the general case follows since both sides are even in $t$.

$(iii)$ The case $u = 0$ is trivial, so let $u \ne 0$ and set $\sigma = C_\varphi \norm{u} \ge \norm[\varphi]{u}$. For $\sigma' > \sigma$, $\int_\Omega \varphi(u/\sigma')\, dx \le 1$ since $\varphi$ is nondecreasing on $[0,\infty)$, and letting $\sigma' \searrow \sigma$ gives $\int_\Omega \varphi(u/\sigma)\, dx \le 1$ by monotone convergence. So
\[
\int_\Omega \varphi(u)\, dx \le \max \set{1,\sigma^{p+1}} = \Lambda(u)
\]
by \eqref{modular-scaling}. Since $\varphi^\ast$ is convex with $\varphi^\ast(0) = 0$ and $\Lambda(u) \ge 1$,
\[
\int_\Omega \varphi^\ast(\psi(u)/\Lambda(u))\, dx \le \frac{1}{\Lambda(u)} \int_\Omega \varphi^\ast(\psi(u))\, dx,
\]
and $(ii)$ gives
\[
\int_\Omega \varphi^\ast(\psi(u))\, dx \le \int_\Omega \varphi(u)\, dx \le \Lambda(u),
\]
so $\int_\Omega \varphi^\ast(\psi(u)/\Lambda(u))\, dx \le 1$ and hence $\norm[\varphi^\ast]{\psi(u)} \le \Lambda(u)$.
\end{proof}

\subsection{A convergence lemma}

The following lemma is \cite[Lemma 4.2]{AroGiaHajVai-2025}, except that the hypothesis of strong convergence in $L^\varphi(\Omega)$ there has been replaced by boundedness in $\X$. The distinction matters. In the critical setting, strong convergence in $L^\varphi(\Omega)$ is not available since $\X \hookrightarrow L^\varphi(\Omega)$ is not compact.

\begin{lemma} \label{lem:conv}
Let $\seq{u_j}$ be bounded in $\X$ with $u_j \to u$ a.e.\! in $\Omega$. Then
\begin{enumroman}
\item $u_j \to u$ in $L^p(\Omega)$,
\item $(\Ap'u_j,v) \to (\Ap'u,v)$ for all $v \in \X$,
\item $(\Ap''u_j,v_j) \to (\Ap''u,v)$ whenever $v_j \to v$ in $L^p(\Omega)$,
\item $\displaystyle \int_\Omega h(u_j)\halfthin \ln |u_j|\, v\, dx \to \int_\Omega h(u)\halfthin \ln |u|\, v\, dx$ for all $v \in \X$,
\item $\displaystyle \int_\Omega f(x,u_j)\, v_j\, dx \to \int_\Omega f(x,u)\, v\, dx$ whenever $\seq{v_j}$ is bounded in $\X$ with $v_j \to v$ in $L^p(\Omega)$ if $f$ satisfies \ref{f1} and \ref{f2}.
\end{enumroman}
\end{lemma}

\begin{proof}
Let $\Lambda$ be as in \eqref{Lambda} and set $\Lambda_0 := \sup_j \Lambda(u_j) < \infty$.

$(i)$ For all measurable $A \incl \Omega$ and $T > 0$,
\[
\int_A |u_j|^p\, dx \le T^p \vol{A} + \int_{\set{|u_j| > T}} \frac{\varphi(u_j)}{\ln\halfthin (e + |u_j|)}\, dx \le T^p \vol{A} + \frac{\Lambda_0}{\ln\halfthin (e + T)}
\]
by Lemma \ref{lem:orlicz} $(iii)$, so $\seq{|u_j|^p}$ is uniformly integrable, and we apply Vitali's convergence theorem.

$(ii)$ Let $\Sigma$ and $d\sigma$ be as in \eqref{Sigma} and set $U_j(x,y) = u_j(x) - u_j(y)$, $U(x,y) = u(x) - u(y)$, and $V(x,y) = v(x) - v(y)$. The sequence $\seq{h(U_j)}$ is bounded in $L^{p'}\!(\Sigma,d\sigma)$ since $\int_\Sigma |h(U_j)|^{p'} d\sigma = \norm{u_j}^p$, and converges $\sigma$-a.e.\! to $h(U)$, so $h(U_j) \wto h(U)$ in $L^{p'}\!(\Sigma,d\sigma)$. Hence
\[
(\Ap'u_j,v) = \half \int_\Sigma h(U_j)\, V\, d\sigma \to \half \int_\Sigma h(U)\, V\, d\sigma = (\Ap'u,v).
\]

$(iii)$ We have
\begin{equation} \label{Ap''}
(\Ap''u_j,v_j) = \mathcal F(u_j,v_j) + \rho_N(p) \int_\Omega h(u_j)\, v_j\, dx
\end{equation}
and
\[
\mathcal F(u_j,v_j) = C_{N,\halfthin p} \iint\limits_{\substack{x, y \in \Omega\\[1pt] |x - y| > 1}} \frac{[h(u_j(x) - u_j(y)) - h(u_j(x))]\, v_j(x)}{|x - y|^N}\, dydx.
\]
The last term in \eqref{Ap''} converges to $\rho_N(p) \int_\Omega h(u)\, v\, dx$ since $h(u_j) \to h(u)$ in $L^{p'}\!(\Omega)$ by $(i)$ and $v_j \to v$ in $L^p(\Omega)$. The integrand in the double integral converges a.e.\! to the corresponding expression for $u$ and $v$, and since $|x - y| > 1$ and
\[
|h(a - b)| \le (|a| + |b|)^{p-1} \le 2^{p-1}\, (|a|^{p-1} + |b|^{p-1}),
\]
it is dominated in absolute value by
\[
\Theta_j(x,y) := (2^{p-1} + 1)(|u_j(x)|^{p-1} + |u_j(y)|^{p-1})\, |v_j(x)|.
\]
By $(i)$ and H\"{o}lder's inequality, $\Theta_j$ converges to the corresponding expression for $u$ and $v$ in $L^1(\Omega \times \Omega)$. The generalized dominated convergence theorem now gives the assertion.

$(iv)$ Set $\zeta_j = h(u_j)\halfthin \ln |u_j|\, v$ and note that $\zeta_j \to h(u)\halfthin \ln |u|\, v$ a.e.\! in $\Omega$. For measurable $A \incl \Omega$,
\[
\int_A |\zeta_j|\, dx \le \int_A |u_j|^{p-1} \lplus |u_j|\, |v|\, dx + \int_A |u_j|^{p-1} \lminus |u_j|\, |v|\, dx,
\]
where $\lminus \tau = \max \set{- \ln \tau,0}$ for $\tau > 0$. By \eqref{holder} and Lemma \ref{lem:orlicz} $(iii)$,
\[
\int_A |u_j|^{p-1} \lplus |u_j|\, |v|\, dx \le 2 \norm[L^{\varphi^\ast}(A)]{\psi(u_j)} \norm[L^\varphi(A)]{v} \le 2 \Lambda_0 \norm[L^\varphi(A)]{v},
\]
which tends to $0$ as $\vol{A} \to 0$, uniformly in $j$ by Lemma \ref{lem:orlicz} $(i)$. Since $\tau^{p-1} \lminus \tau \le 1/e\, (p - 1)$ for $\tau > 0$,
\[
\int_A |u_j|^{p-1} \lminus |u_j|\, |v|\, dx \le \frac{1}{e\, (p - 1)} \int_A |v|\, dx,
\]
which tends to $0$ as $\vol{A} \to 0$ as well. So $\seq{\zeta_j}$ is uniformly integrable, and Vitali's convergence theorem applies.

$(v)$ Since $\seq{v_j}$ is bounded in $\X$ and $v_j \to v$ in $L^p(\Omega)$, a subsequence of $\seq{v_j}$ converges weakly in $\X$ to $v$, so $v \in \X$. By \eqref{growth-f} with $\eps = 1$, $|f(x,u_j)\, v| \le |u_j|^{p-1} \abs{\ln |u_j|} |v| + K_1\, |v|$, and the right-hand side is uniformly integrable by the argument in $(iv)$, so
\begin{equation} \label{v}
\int_\Omega f(x,u_j)\, v\, dx \to \int_\Omega f(x,u)\, v\, dx
\end{equation}
by Vitali's convergence theorem. For any $\eps > 0$,
\begin{equation} \label{vj-v}
\abs{\int_\Omega f(x,u_j)(v_j - v)\, dx} \le \eps \int_\Omega |u_j|^{p-1} \abs{\ln |u_j|} |v_j - v|\, dx + K_\eps \int_\Omega |v_j - v|\, dx
\end{equation}
by \eqref{growth-f}. By \eqref{holder} and Lemma \ref{lem:orlicz} $(iii)$,
\[
\int_\Omega |u_j|^{p-1} \lplus |u_j|\, |v_j - v|\, dx \le 2 \norm[\varphi^\ast]{\psi(u_j)} \norm[\varphi]{v_j - v} \le 2\halfthin C_\varphi\, \Lambda(u_j) \norm{v_j - v},
\]
which is bounded, and $\tau^{p-1} \lminus \tau \le 1/e\, (p - 1)$ for $\tau > 0$, so \eqref{vj-v} together with H\"{o}lder's inequality gives
\[
\abs{\int_\Omega f(x,u_j)(v_j - v)\, dx} \le C \eps + \left[\frac{\eps}{e\, (p - 1)} + K_\eps\right] \vol{\Omega}^{1/p'} \pnorm{v_j - v}
\]
for some constant $C > 0$ independent of $\eps$ and $j$. First letting $j \to \infty$, then letting $\eps \to 0$, and combining with \eqref{v} gives the assertion.
\end{proof}

\subsection{The cohomological index} \label{subsec:index}

Both the eigenvalues of problem \eqref{e-value-prob} and the nontrivial critical groups of \S \ref{subsec:morse} are built from the $\Z_2$-cohomological index of Fadell and Rabinowitz \cite{MR0478189}, which we recall here for the convenience of the reader. Let $W$ be a Banach space and let $\A$ denote the class of symmetric subsets of $W \setminus \set{0}$.

\begin{definition}[{\cite{MR0478189}}] \label{def:index}
For $A \in \A$, let $\overline{A} = A/\Z_2$ be the quotient space of $A$ with each $u$
and $- u$ identified, let $g : \overline{A} \to \R P^\infty$ be the classifying map
of $\overline{A}$, and let $g^\ast : H^\ast(\R P^\infty) \to H^\ast(\overline{A})$ be
the induced homomorphism of the Alexander-Spanier cohomology rings. The {\em
cohomological index} of $A$ is defined by
\[
i(A) = \begin{cases}
0 & \text{if } A = \emptyset\\[5pt]
\sup \set{m \ge 1 : g^\ast(\omega^{m-1}) \ne 0} & \text{if } A \ne \emptyset,
\end{cases}
\]
where $\omega \in H^1(\R P^\infty)$ is the generator of the polynomial ring
$H^\ast(\R P^\infty) = \Z_2[\omega]$.
\end{definition}

\begin{example} \label{ex:index}
The classifying map of the unit sphere $S^m$ in $\R^{m+1}$, $m \ge 0$ is the inclusion
$\R P^m \hookrightarrow \R P^\infty$, which induces isomorphisms on the cohomology
groups $H^l$ for $l \le m$, so $i(S^m) = m + 1$.
\end{example}

The following proposition collects the properties of the index that we need.

\begin{proposition}[{\cite{MR0478189}}] \label{prop:index}
The index $i : \A \to \N \cup \set{0,\infty}$ has the following properties.
\begin{properties}{i}
\item {\em Definiteness:} $i(A) = 0$ if and only if $A = \emptyset$.
\item {\em Monotonicity:} If there is an odd continuous map from $A$ to $B$, in
particular if $A \incl B$, then $i(A) \le i(B)$. Equality holds when the map is an odd
homeomorphism.
\item {\em Dimension:} $i(A) \le \dim W$.
\item {\em Continuity:} If $A$ is closed, then it has a closed neighborhood
$V \in \A$ with $i(V) = i(A)$. If $A$ is compact, then for small $\delta > 0$ we may take
$V = \set{u \in W : \operatorname{dist}(u,A) \le \delta}$.
\item {\em Subadditivity:} If $A$ and $B$ are closed, then
$i(A \cup B) \le i(A) + i(B)$.
\item {\em Stability:} If $SA$ is the suspension of $A \ne \emptyset$, obtained as
the quotient space of $A \times [-1,1]$ with $A \times \set{1}$ and
$A \times \set{-1}$ collapsed to different points, then $i(SA) = i(A) + 1$.
\item {\em Piercing property:} If $C$, $C_0$, and $C_1$ are closed and
$\zeta : C \times [0,1] \to C_0 \cup C_1$ is a continuous map with
$\zeta(-u,t) = - \zeta(u,t)$ for all $(u,t) \in C \times [0,1]$, $\zeta(C \times [0,1])$
closed, $\zeta(C \times \set{0}) \incl C_0$, and $\zeta(C \times \set{1}) \incl C_1$,
then $i(\zeta(C \times [0,1]) \cap C_0 \cap C_1) \ge i(C)$.
\item {\em Neighborhood of zero:} If $U$ is a bounded closed symmetric neighborhood of
$0$, then $i(\partial U) = \dim W$.
\end{properties}
\end{proposition}

\subsection{Minimax eigenvalues} \label{subsec:eigen}

Let
\[
\M_p = \bgset{u \in \X : \pnorm{u}^p = p}, \qquad \I = \restr{I_p}{\M_p}
\]
(see \eqref{Ip}) and let
\[
\I^a = \set{u \in \M_p : \I(u) \le a}, \qquad \I_a = \set{u \in \M_p : \I(u) \ge a}
\]
for $a \in \R$. Let $\F$ denote the class of symmetric subsets of $\M_p$, let $i$ denote the cohomological index (see Definition \ref{def:index}), and set
\begin{equation} \label{eigen}
\lambda_k := \inf_{\substack{M \in \F\\[1pt] i(M) \ge k}}\, \sup_{u \in M}\, \I(u), \quad k \ge 1.
\end{equation}

\begin{proposition}[{\cite[Theorem 4.6]{ArHaPe}}] \label{prop:eigen}
Let $\Omega \subset \R^N$ be a bounded Lipschitz domain and let $p \in (1,\infty)$. Then $\lambda_k \nearrow \infty$ is a sequence of eigenvalues of problem \eqref{e-value-prob}. Moreover, if $\lambda_k < a < \lambda_{k+1}$, then
\begin{equation} \label{index-chain}
i(\I^{\lambda_k}) = i(\M_p \setminus \I_a) = i(\I^a) = i(\M_p \setminus \I_{\lambda_{k+1}}) = k.
\end{equation}
\end{proposition}

It is more convenient to work with the Rayleigh quotient
\begin{equation} \label{rayleigh}
\tI(u) = \frac{\E(u,u)}{\pnorm{u}^p}, \quad u \in \X \setminus \set{0},
\end{equation}
which is $0$-homogeneous (i.e., $\tI(tu) = \tI(u)$ for every $t > 0$), continuous, even, and satisfies $\tI\big|_{\M_p} = \I$. We have
\[
\inf_{u \in \X \setminus \set{0}} \tI(u) = \lambda_1,
\]
so
\begin{equation} \label{lambda1}
\E(u,u) \ge \lambda_1 \pnorm{u}^p \quad \forall u \in \X.
\end{equation}
The set $\M_p$ is {\em not} bounded in $\X$ since, with $u_k$ as in \eqref{bubble}, the normalizations $p^{1/p}\, u_k/\pnorm{u_k} \in \M_p$ have norms tending to infinity. So we transport the index information in \eqref{index-chain} to spheres $S_\rho = \set{u \in \X : \norm{u} = \rho}$ by radial projection, which is legitimate since $\tI$ is $0$-homogeneous.

\begin{lemma} \label{lem:transport}
Let $\rho > 0$ and let $\pi_\rho : \X \setminus \set{0} \to S_\rho,\, \pi_\rho(u) = \rho\halfthin u/\norm{u}$. Then $\restr{\pi_\rho}{\M_p} : \M_p \to S_\rho$ is an odd homeomorphism with inverse $v \mapsto p^{1/p}\, v/\pnorm{v}$, $\tI \comp \pi_\rho = \tI$, and
\[
i(\{u \in S_\rho : \tI(u) \le a\}) = i(\I^a), \qquad i(\{u \in S_\rho : \tI(u) < a\}) = i(\M_p \setminus \I_a)
\]
for all $a \in \R$.
\end{lemma}

\begin{proof}
Both maps are continuous and odd since $\norm{\cdot}$ and $\pnorm{\cdot}$ are continuous norms that do not vanish on $\M_p$ and $S_\rho$, respectively, and are mutual inverses. The identity $\tI \comp \pi_\rho = \tI$ is the $0$-homogeneity of $\tI$, and the index identities then follow from the monotonicity property $(i_2)$ of Proposition \ref{prop:index} applied to $\restr{\pi_\rho}{\M_p}$ and its inverse.
\end{proof}

\subsection{\hspace{-0.22pt}Cohomological local splitting} \label{subsec:morse}

Let $W$ be a Banach space, let $\Phi \in C^1(W,\R)$, and let
\[
\Phi^a = \set{v \in W : \Phi(v) \le a}
\]
for $a \in \R$. Let $u$ be a critical point of $\Phi$ with $\Phi(u) = c$. The {\em critical groups} of $\Phi$ at $u$ are defined by
\[
C^q(\Phi,u) = H^q\big(\Phi^c \cap U,\ \Phi^c \cap U \setminus \set{u}\big), \qquad q \ge 0,
\]
where $U$ is any neighborhood of $u$ and $H^\ast$ denotes Alexander-Spanier cohomology with $\Z_2$-coefficients. These groups do not depend on $U$ by the excision property. In particular, $u$ need not be an isolated critical point. Isolation will be required only in Proposition \ref{prop:homotopy}.

We write
\[
B_\rho = \set{u \in W : \norm{u} < \rho}, \qquad S_\rho = \set{u \in W : \norm{u} = \rho}.
\]
Nontrivial critical groups at the origin will be produced by the following notion, which goes back to \cite{MR1700283} (see also \cite{MR2640827,MR2661274}).

\begin{definition} \label{def:splitting}
We say that $\Phi$ has a {\em cohomological local splitting near the origin in dimension $k$}, $1 \le k < \infty$ if there are $\rho > 0$ and disjoint nonempty closed symmetric subsets $A_0$ and $B_0$ of $S_\rho$ with
\begin{equation} \label{split-index}
i(A_0) = i(S_\rho \setminus B_0) = k
\end{equation}
such that
\begin{equation} \label{split-sign}
\left\{\begin{aligned}
\Phi(tu) & \le 0 && \forall u \in A_0,\, 0 \le t \le 1,\\[5pt]
\Phi(tu) & > 0 && \forall u \in B_0,\, 0 < t \le 1.
\end{aligned}\right.
\end{equation}
\end{definition}

This is the special case $h = \id$, $\M = S_\rho$ of \cite[Definition 3.33]{MR2640827}, where $\M$ is any bounded symmetric subset of $W \setminus \set{0}$ radially homeomorphic to the unit sphere and $h$ is a homeomorphism of the cone over $\M$ onto a neighborhood of the origin. For the scaled form of the definition, in which $tu$ is replaced by the orbit of $u$ under a one-parameter group of scalings, see \cite[Definition 2.28]{MR5043800}. The special case above is all that we shall need. Note that \eqref{split-index} forces $B_0 \ne \emptyset$ since $i(S_\rho) = \dim W = \infty$ by Proposition \ref{prop:index} $(i_8)$.

\begin{proposition}[{\cite[Theorem 2.29]{MR5043800}, see also \cite[Proposition 3.34]{MR2640827}}] \label{prop:PAO334}
If $\Phi$ has a cohomological local splitting near the origin in dimension $k$, then $C^k(\Phi,0) \ne 0$.
\end{proposition}

We shall also use the homotopy invariance of the critical groups in the following form due to Corvellec and Hantoute \cite{MR1926378} (see also \cite[Theorem I.5.6]{MR1196690} and \cite[Theorem 5.16]{MR1400007}).

\begin{proposition}[{\cite[Theorem 2.1]{MR1926378}}] \label{prop:homotopy}
Let $\Phi_\tau : W \to \R,\, \tau \in [0,1]$ be a family of $C^1$-functionals with $\Phi_\tau(0) = 0$. Assume that there exists $\rho > 0$ such that each $\Phi_\tau$ satisfies the Palais-Smale condition on $B_\rho$ and has no critical point in $B_\rho \setminus \set{0}$ and that the mapping $[0,1] \to C^1(B_\rho),\, \tau \mapsto \Phi_\tau$ is continuous. Then $C^q(\Phi_\tau,0)$ is independent of $\tau$.
\end{proposition}

\section{Hypotheses and elementary estimates} \label{sec:problem}

Let $0 < \mu < p^2/N$ and assume \ref{f1}--\ref{f3}. Hypotheses \ref{f1} and \ref{f2} give, for any $\eps > 0$, constants $K_\eps > 0$ and $L_\eps \ge 0$ such that
\begin{equation} \label{growth-f}
|f(x,t)| \le \eps\, |t|^{p-1} \abs{\ln |t|} + K_\eps, \qquad |F(x,t)| \le \frac{\eps}{p}\, |t|^p \abs{\ln |t|} + L_\eps
\end{equation}
for all $t \in \R$ and a.e.\! $x \in \Omega$. Indeed, \ref{f2} gives an $M_\eps > 1$ such that $|f(x,t)| \le \eps\, |t|^{p-1} \ln |t|$ for $|t| > M_\eps$, and $f$ is bounded on $\Omega \times [- M_\eps,M_\eps]$ by \ref{f1}. Note that $f \equiv 0$ satisfies \ref{f1}--\ref{f3} with $\delta = c_0 = 0$, and so does $f(x,t) = \lambda\, h(t)$ for all $\lambda \in \R$.

\subsection{The critical primitive} \label{subsec:two-parameters}

Integrating \eqref{g} gives
\begin{equation} \label{Gexplicit}
\Gma(t) = \begin{cases}
\dfrac{\alpha}{p^2}\, |t|^p\, (\ln |t|^p - 1) & \text{if } |t| \le 1\\[12.5pt]
\dfrac{\mu}{p^2}\, |t|^p\, (\ln |t|^p - 1) + \dfrac{\mu - \alpha}{p^2} & \text{if } |t| > 1,
\end{cases}
\end{equation}
so that $\Gma(t) \ge - \alpha/p^2$, the minimum being attained at $|t| = 1$ since $\tau \mapsto \tau^p\, (p \ln \tau - 1)$ attains its minimum $-1$ on $(0,\infty)$ there. In particular, $\Gma$ is even, so $\Phi$ is even whenever $f(x,\cdot)$ is odd. Writing
\begin{equation} \label{Gpieces}
G_\alpha(t) := \frac{\alpha}{p^2}\, |t|^p\, (\ln |t|^p - 1), \qquad G^+(t) := \frac{1}{p}\, |t|^p \lplus |t| - \frac{1}{p^2}\, (|t|^p - 1)^+,
\end{equation}
so that $G^+ \ge 0$ vanishes identically on $[-1,1]$ and $(G^+)'(t) = h(t)\halfthin \lplus |t|$, a direct computation from \eqref{Gexplicit} gives the splitting
\begin{equation} \label{Gsplit}
\Gma = G_\alpha + (\mu - \alpha)\, G^+,
\end{equation}
which separates the two parameters. Here $G_\alpha$ carries the behaviour at the origin and $(\mu - \alpha)\, G^+$, which lives on $\set{|t| > 1}$, the remaining growth at infinity. Finally, we record the identity on which the boundedness of Palais-Smale sequences rests,
\begin{equation} \label{Gmu}
t\halfthin \gma(t) - p\halfthin \Gma(t) = \frac{\alpha}{p}\, |t|^p + \frac{\mu - \alpha}{p}\, (|t|^p - 1)^+ \ge 0,
\end{equation}
verified separately on $\set{|t| \le 1}$ and $\set{|t| > 1}$ from \eqref{Gexplicit}.

The following elementary consequence of the continuous embedding $\X \hookrightarrow L^\varphi(\Omega)$ will be used repeatedly. It says that the $L^p$ mass of $u$ carried by the set where $u$ is large is of {\em lower order} than $\norm{u}^p$.

\begin{lemma} \label{lem:tail}
For all $u \in \X \setminus \set{0}$ and $R > 0$,
\[
\int_{\set{|u| > R}} |u|^p\, dx \le \frac{C_\varphi^{p+1} \norm{u}^p}{\ln\halfthin (e + R/\norm{u})}.
\]
In particular,
\[
\int_{\set{|u| > R}} |u|^p\, dx = \o(\norm{u}^p) \hquad \text{as } \norm{u} \to 0
\]
for each fixed $R > 0$.
\end{lemma}

\begin{proof}
Set $v = u/\norm{u}$ and $T = R/\norm{u}$. Then
\[
\int_{\set{|u| > R}} |u|^p\, dx = \norm{u}^p \int_{\set{|v| > T}} \frac{\varphi(v)}{\ln\halfthin (e + |v|)}\, dx \le \frac{\norm{u}^p}{\ln\halfthin (e + T)} \int_\Omega \varphi(v)\, dx,
\]
and
\[
\int_\Omega \varphi(v)\, dx \le \Lambda(v) = C_\varphi^{p+1}
\]
by Lemma \ref{lem:orlicz} $(iii)$ since $\norm{v} = 1$ and $C_\varphi \ge 1$.
\end{proof}

Two elementary facts about the quantity $\int_\Omega |u|^p \lminus |u|\, dx$ will be used repeatedly. First, since $\tau^p \ln\halfthin (1/\tau) \le 1/ep$ for $\tau \in (0,1)$,
\begin{equation} \label{lnminus}
0 \le |t|^p \lminus |t| \le \frac{1}{ep} \quad \forall t \in \R
\end{equation}
and hence
\[
\int_\Omega |u_j|^p \lminus |u_j|\, dx \to \int_\Omega |u|^p \lminus |u|\, dx
\]
whenever $u_j \to u$ a.e.\! in $\Omega$ by bounded convergence. Second, near the origin the
crude bound \eqref{lnminus} is too lossy, and we use instead the following consequence of
Jensen's inequality.

\begin{lemma} \label{lem:lnminus}
Let $u \in \X$ with $0 < \pnorm{u} \le \min \bgset{1,\vol{\Omega}^{1/p}}$. Then
\[
\int_\Omega |u|^p \lminus |u|\, dx \le \pnorm{u}^p\halfthin \ln \frac{1}{\pnorm{u}} + k_1 \pnorm{u}^p,
\]
where $k_1 = 1 + \dfrac{\ln \vol{\Omega}}{p}$.
\end{lemma}

\begin{proof}
Let $\Omega_- = \set{x \in \Omega : 0 < |u(x)| < 1}$, $m = \vol{\Omega_-}$, and $a = \int_{\Omega_-} |u|^p\, dx$. Then $a \le \min \bgset{m,\pnorm{u}^p}$. The case $a = 0$ is trivial, so we assume that $a > 0$. Since $s \mapsto s \ln\halfthin (1/s)$ is concave on $[0,\infty)$, Jensen's inequality for the probability measure $dx/m$ on $\Omega_-$ applied to $s = |u|^p$ gives
\[
\int_\Omega |u|^p \lminus |u|\, dx = \frac{1}{p} \int_{\Omega_-} |u|^p \ln \frac{1}{|u|^p}\, dx \le g(a),
\]
where
\[
g(\tau) = \frac{\tau}{p}\, \ln \frac{m}{\tau}.
\]
Now, $g$ is increasing on $(0,m/e)$ with $g \le m/ep$ on $(0,m]$. If $\pnorm{u}^p \le m/e$, then $a \le \pnorm{u}^p \le m/e$ and
\[
g(a) \le g(\pnorm{u}^p) = \frac{\pnorm{u}^p}{p}\, \ln \frac{m}{\pnorm{u}^p} \le \frac{\pnorm{u}^p}{p}\, \ln \frac{\vol{\Omega}}{\pnorm{u}^p} = \pnorm{u}^p\halfthin \ln \frac{1}{\pnorm{u}} + \frac{\ln \vol{\Omega}}{p} \pnorm{u}^p.
\]
Otherwise $m < e \pnorm{u}^p$ and $g(a) \le m/ep < \pnorm{u}^p$, while the right-hand side of the asserted inequality is $\pnorm{u}^p\halfthin \ln\halfthin (\vol{\Omega}/\pnorm{u}^p)/p + \pnorm{u}^p \ge \pnorm{u}^p$ since $\pnorm{u}^p \le \vol{\Omega}$. In either case, the bound holds.
\end{proof}

The next identity is the engine of our compactness statement. Set
\begin{equation} \label{H}
\mathcal H(u) = \frac{1}{p} \int_\Omega [uf(x,u) - pF(x,u)]\, dx + \frac{\alpha}{p^2} \pnorm{u}^p + \frac{\mu - \alpha}{p^2} \int_\Omega (|u|^p - 1)^+\, dx
\end{equation}
for $u \in \X$.

\begin{lemma} \label{lem:H}
Assume \ref{f3}. Then
\begin{equation} \label{H-identity}
\Phi(u) - \frac{1}{p} \dualp{\Phi'(u)}{u} = \mathcal H(u) \ge \frac{\mu - \delta}{p^2} \pnorm{u}^p + a_0 \quad \forall u \in \X,
\end{equation}
where
\[
a_0 = - \frac{\vol{\Omega}}{p} \left(c_0 + \frac{\mu - \alpha}{p}\right) \le 0.
\]
\end{lemma}

\begin{proof}
By \eqref{functional}, \eqref{derivative}, and \eqref{Gmu},
\begin{multline*}
\Phi(u) - \frac{1}{p} \dualp{\Phi'(u)}{u} = \frac{1}{p} \int_\Omega [uf(x,u) - pF(x,u)]\, dx\\[5pt]
+ \frac{1}{p} \int_\Omega [u\halfthin \gma(u) - p\halfthin \Gma(u)]\, dx = \mathcal H(u).
\end{multline*}
\ref{f3} bounds the first integral in \eqref{H} below by $- (\delta/p) \pnorm{u}^p - c_0 \vol{\Omega}$, while $(|t|^p - 1)^+ \ge |t|^p - 1$ gives $\int_\Omega (|u|^p - 1)^+\, dx \ge \pnorm{u}^p - \vol{\Omega}$. Adding the three terms gives the bound.
\end{proof}

We also record the behaviour of $F + \Gma$ at infinity, which uses only \ref{f1} and \ref{f2}.

\begin{lemma} \label{lem:infinity}
Assume \ref{f1} and \ref{f2}. Then
\begin{enumroman}
\item there exist $c_1, c_2 > 0$ such that
    \[
    F(x,t) + \Gma(t) \ge c_1\, |t|^p \ln\halfthin (e + |t|) - c_2 \quad \forall t \in \R,\, \text{a.e.\! } x \in \Omega,
    \]
    and in particular, $(F(x,t) + \Gma(t))/|t|^p \to + \infty$ as $|t| \to \infty$, uniformly in $x$,
\item for any finite dimensional subspace $Y$ of $\X$,
    \[
    \Phi(u) \to - \infty \hquad \text{as } \norm{u} \to \infty,\, u \in Y,
    \]
    and in particular, $\Phi(tu) \to - \infty$ as $t \to \infty$ for every $u \in \X \setminus \set{0}$,
\item $\Phi$ is bounded from above on bounded subsets of $\X$.
\end{enumroman}
\end{lemma}

\begin{proof}
$(i)$ For $|t| \ge e$,
\[
F(x,t) + \Gma(t) \ge \frac{\mu}{2p}\, |t|^p \ln |t| - \frac{\mu}{p^2}\, |t|^p - L_{\mu/2}
\]
by \eqref{growth-f} with $\eps = \mu/2$ and \eqref{Gexplicit} since $\alpha \le \mu$, and $F + \Gma$ is bounded on $\Omega \times [-e,e]$ by \ref{f1} and the continuity of $\Gma$.

$(ii)$ Since $Y$ is finite dimensional and hence all norms on $Y$ are equivalent,
\[
\frac{1}{p}\, \E(u,u) \le c_3 \pnorm{u}^p \quad \forall u \in Y
\]
for some constant $c_3 > 0$ by \eqref{E-vs-norm}. By part $(i)$, there exists $c_4 > 0$ such that
\[
F(x,t) + \Gma(t) \ge (c_3 + 1)\, |t|^p - c_4 \quad \forall t \in \R,\, \text{a.e.\! } x \in \Omega.
\]
Then
\[
\Phi(u) \le c_4 \vol{\Omega} - \pnorm{u}^p \quad \forall u \in Y,
\]
and the assertion follows since $\pnorm{\cdot}$ is a norm on $Y$.

$(iii)$ By \eqref{Gexplicit}, $- \int_\Omega \Gma(u)\, dx \le \alpha \vol{\Omega}/p^2$, and by \eqref{growth-f} with $\eps = 1$ and Lemma \ref{lem:log} $(b)$ below, $\int_\Omega |F(x,u)|\, dx$ is bounded on bounded subsets of $\X$.
\end{proof}

\subsection{The origin} \label{subsec:origin}

Hypotheses \ref{f1}--\ref{f3} suffice for everything in Sections \ref{sec:log}, \ref{sec:PS}, and \ref{sec:border}. The results beyond compactness use in addition one of the two hypotheses at the origin, namely, \ref{f4} in the spectral case $\alpha = 0$ and the weaker one-sided bound \ref{f5} when $\alpha > 0$. Note that \ref{f4} implies \ref{f5} with $C_f = 0$.

Hypotheses \ref{f1}, \ref{f2}, and \ref{f4} give, for any $\eps > 0$, a constant $B_\eps > 0$ such that
\begin{equation} \label{growth0}
|f(x,t)| \le \eps\, |t|^{p-1} \lplus |t| + B_\eps\, |t|^{p-1}, \qquad |F(x,t)| \le \eps\, |t|^p \lplus |t| + B_\eps\, |t|^p
\end{equation}
for all $t \in \R$ and a.e.\! $x \in \Omega$. Indeed, \ref{f4} gives a $d > 0$ such that $|f(x,t)| \le |t|^{p-1}$ for $|t| \le d$, while \ref{f2} gives an $M_\eps > 1$ such that $|f(x,t)| \le \eps\, |t|^{p-1} \ln |t|$ for $|t| \ge M_\eps$. For $d < |t| < M_\eps$, the function $f$ is bounded by \ref{f1}. {\em Observe that \eqref{growth0} carries no additive constant}. This will matter in Section \ref{sec:origin} and Appendix \ref{sec:Linfty}. We also record, again from \ref{f4}, that
\begin{equation} \label{G-small}
\eta_\delta := \esssup_{x \in \Omega}\, \sup_{0 < |\tau| \le \delta}\, \frac{|F(x,\tau)|}{|\tau|^p} \to 0 \hquad \text{as } \delta \to 0^+.
\end{equation}

Both $f \equiv 0$ and, more generally,
\[
f(x,t) = a(x)\, h(t)\, (\lplus |t|)^\gamma,
\]
where $a \ge 0$ is in $L^\infty(\Omega)$ and $\gamma \in [0,1)$, satisfy \ref{f1}--\ref{f4} with $\delta = c_0 = 0$. Indeed, \ref{f4} holds since such an $f$ vanishes identically on $\Omega \times [-1,1]$, \ref{f3} holds since
\[
pF(x,t) = p\halfthin a(x) \int_1^{|t|} \tau^{p-1}\, (\ln \tau)^\gamma\, d\tau \le a(x)\, |t|^p\, (\ln |t|)^\gamma = tf(x,t)
\]
for $|t| > 1$, and \ref{f2} holds since $\gamma < 1$.

Hypothesis \ref{f5} is weaker. We recall that it holds for $f \equiv 0$ with $C_f = 0$ and for $f(x,t) = \lambda\, h(t)$ with $C_f = \lambda^+$. We record next what it gives near the origin.

\begin{lemma} \label{lem:near-zero}
Assume \ref{f1}, \ref{f2}, and \ref{f5}. Then for any $\eps > 0$, there exists $\rho_\eps > 0$ such that
\begin{equation} \label{near-zero}
p \int_\Omega F(x,u)\, dx \le (C_f + 1) \pnorm{u}^p + \eps \left(\int_\Omega |u|^p \abs{\ln |u|} dx + \norm{u}^p\right)
\end{equation}
for all $u \in \X$ with $\norm{u} \le \rho_\eps$. If $L_\eps$ may be taken to be $0$ in \eqref{growth-f}, then \eqref{near-zero} holds without the term $\norm{u}^p$.
\end{lemma}

\begin{proof}
By \ref{f5}, there exists $d > 0$ such that $pF(x,t) \le (C_f + 1)\, |t|^p$ for $|t| \le d$ and a.e.\! $x \in \Omega$. For $|t| > d$, we use \eqref{growth-f} in the form
\[
pF(x,t) \le \eps\, |t|^p \abs{\ln |t|} + p L_\eps \le \eps\, |t|^p \abs{\ln |t|} + \frac{p L_\eps}{d^p}\, |t|^p.
\]
So
\[
p \int_\Omega F(x,u)\, dx \le (C_f + 1) \pnorm{u}^p + \eps \int_\Omega |u|^p \abs{\ln |u|} dx + \frac{p L_\eps}{d^p} \int_{\set{|u| > d}} |u|^p\, dx,
\]
and the last integral is $\le \eps\, d^p \norm{u}^p/(p L_\eps)$ for $\norm{u}$ sufficiently small by Lemma \ref{lem:tail}.
\end{proof}

\section{Two logarithmic estimates} \label{sec:log}

\begin{lemma} \label{lem:log}
For all $u \in \X$,
\begin{enumroman}
\item[$(a)$] $\displaystyle \int_\Omega |u|^p \ln |u|\, dx \le \frac{N}{p^2}\, \E(u,u) + \pnorm{u}^p\halfthin \ln \pnorm{u} + \frac{Nk_0}{p^2} \pnorm{u}^p$,
\item[$(b)$] $\displaystyle \int_\Omega |u|^p \abs{\ln |u|} dx \le \frac{N}{p^2}\, \E(u,u) + \pnorm{u}^p |\!\ln \pnorm{u}\!| + k_2 \pnorm{u}^p$, where $k_2 = \dfrac{Nk_0}{p^2} + \dfrac{2 \vol{\Omega}}{ep}$.
\end{enumroman}
\end{lemma}

\begin{proof}
$(a)$ is \eqref{logsob}. For $(b)$, we may assume that $u \ne 0$. Since $\abs{\ln \tau} = \ln \tau + 2 \lminus \tau$ for $\tau > 0$,
\begin{equation} \label{split-abs}
\int_\Omega |u|^p \abs{\ln |u|} dx = \int_\Omega |u|^p \ln |u|\, dx - 2 \int_{\set{|u| < 1}} |u|^p \ln |u|\, dx.
\end{equation}
If $\pnorm{u} \ge 1$, since $- \tau^p \ln \tau \le 1/ep$ for $\tau > 0$,
\[
- \int_{\set{|u| < 1}} |u|^p \ln |u|\, dx \le \frac{\vol{\Omega}}{ep} \le \frac{\vol{\Omega}}{ep} \pnorm{u}^p,
\]
so $(b)$ follows from \eqref{split-abs} and $(a)$. If $0 < \pnorm{u} < 1$, then noting that $\ln \pnorm{u} < 0$ and writing $v = |u|/\pnorm{u}$ gives
\begin{multline*}
- \int_{\set{|u| < 1}} |u|^p \ln |u|\, dx = - \ln \pnorm{u} \int_{\set{|u| < 1}} |u|^p\, dx - \int_{\set{|u| < 1}} |u|^p \ln \frac{|u|}{\pnorm{u}}\, dx\\[5pt]
\le - \pnorm{u}^p\halfthin \ln \pnorm{u} - \pnorm{u}^p \int_{\set{|u| < 1}} v^p \ln v\, dx \le \pnorm{u}^p |\!\ln \pnorm{u}\!| + \frac{\vol{\Omega}}{ep} \pnorm{u}^p,
\end{multline*}
so $(b)$ follows from \eqref{split-abs} and $(a)$ again.
\end{proof}

Together with Lemma \ref{lem:lnminus}, Lemma \ref{lem:log} $(a)$ bounds the critical potential near the origin. The geometry of $\Phi$ there depends on this estimate.

\begin{lemma} \label{lem:Gbound}
Let $0 \le \alpha \le \mu$ and let $u \in \X$ with $0 < \pnorm{u} \le \min \bgset{1,\vol{\Omega}^{1/p}}$. Then
\begin{equation} \label{Gbound}
p \int_\Omega \Gma(u)\, dx \le \frac{\mu N}{p^2}\, \E(u,u) - \alpha \pnorm{u}^p\halfthin \ln \frac{1}{\pnorm{u}} + k_3 \pnorm{u}^p,
\end{equation}
where $k_3 = \dfrac{\mu Nk_0}{p^2} + (\mu - \alpha)\, k_1$.
\end{lemma}

\begin{proof}
Set
\[
P = \int_\Omega |u|^p \lplus |u|\, dx, \qquad M = \int_\Omega |u|^p \lminus |u|\, dx.
\]
Then
\begin{equation} \label{bdd-3}
p \int_\Omega \Gma(u)\, dx = \mu P - \alpha M - \frac{\alpha}{p} \pnorm{u}^p - \frac{\mu - \alpha}{p} \int_\Omega (|u|^p - 1)^+\, dx \le \mu P - \alpha M
\end{equation}
by \eqref{Gpieces} and \eqref{Gsplit}. Writing $\mu P - \alpha M = \mu\, (P - M) + (\mu - \alpha)\, M$ and estimating the first term by Lemma \ref{lem:log} $(a)$ and the second by Lemma \ref{lem:lnminus} gives
\begin{multline*}
\mu P - \alpha M \le \mu \left[\frac{N}{p^2}\, \E(u,u) + \pnorm{u}^p\halfthin \ln \pnorm{u} + \frac{Nk_0}{p^2} \pnorm{u}^p\right]\\[5pt]
+ (\mu - \alpha)\halfthin \bigg[\!\pnorm{u}^p\halfthin \ln \frac{1}{\pnorm{u}} + k_1 \pnorm{u}^p\!\bigg].
\end{multline*}
The two logarithmic terms combine into $- \alpha \pnorm{u}^p\halfthin \ln\halfthin (1/\pnorm{u})$ and \eqref{Gbound} follows.
\end{proof}

When $\alpha = 0$, the critical potential is $\mu\halfthin G^+$ and the logarithmic term in \eqref{Gbound} is absent. When $\alpha > 0$, that term is a genuine gain and is what makes Proposition \ref{thm:min} true. Thus, the term $\pnorm{u}^p\halfthin \ln \pnorm{u}$ in Lemma \ref{lem:log} $(a)$ is not to be discarded, and the constant $N/p^2$, which governs both Theorem \ref{thm:PS} and Proposition \ref{thm:min}, is sharp. Both points are explained by the following concentrating family, which also shows that the restriction $\mu < p^2/N$ cannot be relaxed.

\begin{remark} \label{rem:sharp}
Let $\seq{u_k}$ be the concentrating family in \eqref{bubble} (see \cite[(3.16)]{AroGiaHajVai-2025}). Then $\pnorm{u_k}^p = \pnorm{u}^p/\ln k \to 0$ and the scaling identity
\begin{equation} \label{scaling}
\E(r^{-N/p}\, u(\cdot/r),r^{-N/p}\, u(\cdot/r)) = \E(u,u) - p\, (\ln r) \pnorm{u}^p
\end{equation}
(see \cite{MR5039463}) applied with $r = 1/k$ gives
\[
\E(u_k,u_k) = p \pnorm{u}^p + \frac{\E(u,u)}{\ln k}, \qquad \int_\Omega |u_k|^p \ln |u_k|\, dx \to \frac{N}{p} \pnorm{u}^p.
\]
So the ratio of the left-hand side of Lemma \ref{lem:log} $(a)$ to $\E(u_k,u_k)$ tends to $N/p^2$ and hence the constant $N/p^2$ is optimal. Moreover, $\norm{u_k}^p \to 2p \pnorm{u}^p$ by \eqref{E-vs-norm} and
\[
\int_\Omega |u_k|^p \lminus |u_k|\, dx \to 0
\]
by Lemma \ref{lem:lnminus}, so
\begin{equation} \label{not-little-o}
\frac{1}{\norm{u_k}^p} \int_\Omega |u_k|^p \lplus |u_k|\, dx \to \frac{N}{2p^2} > 0.
\end{equation}

The norms $\norm{u_k}$ do not tend to $0$ here, but a diagonal choice makes them do so. Given $s \in (0,1)$, choose $k = k(s)$ with $\ln k(s) \ge (\ln s)^2$ and set $u^s = su_{k(s)}$. Then $\norm{u^s} = s\, \|u_{k(s)}\| \to 0$ as $s \to 0^+$. Since $u_k$ is supported in the ball $B/k$ and $\tau^p \lminus \tau \le 1/ep$ for $\tau > 0$,
\[
\int_\Omega |u^s|^p \lplus |u^s|\, dx = s^p \left[\int_\Omega |u_{k(s)}|^p \ln |u_{k(s)}|\, dx + (\ln s)\, |u_{k(s)}|_p^p\right] + \O(k(s)^{-N}).
\]
Here $(\ln s)\, |u_{k(s)}|_p^p = (\ln s) \pnorm{u}^p/\ln k(s) \to 0$ and $k(s)^{-N} = \o(s^p)$, so the ratio in \eqref{not-little-o} tends to $N/2p^2$ along $\seq{u^s}$ as well. Hence
\begin{equation} \label{not-little-o2}
\int_\Omega |u|^p \lplus |u|\, dx \ne \o(\norm{u}^p) \hquad \text{as } \norm{u} \to 0,
\end{equation}
which is why the term $(\mu - \alpha) \int_\Omega G^+(u)\, dx$ has to be estimated by Lemma \ref{lem:Gbound}, rather than discarded, and why the case $\alpha = 0$ (in which that term is the whole critical potential) requires the deformation of Section \ref{sec:origin}. Finally, when $f(x,t) = \lambda\, h(t)$, for every fixed $s > 0$,
\begin{equation} \label{bubble-limit}
\frac{p\, \Phi(su_k)}{\norm{su_k}^p} \to \half \left(1 - \frac{\mu N}{p^2}\right) \hquad \text{as } k \to \infty
\end{equation}
since $\pnorm{u_k}^p/\norm{u_k}^p \to 0$ annihilates both the $\lambda$ term and the term $\mu\, (\ln s) \pnorm{u_k}^p$. Consequently, the following hold.
\begin{enumroman}
\item For $\mu > p^2/N$, the origin is {\em not} a local minimizer of $\Phi$ (taking $s$ small and then $k$ large produces points of arbitrarily small norm at which $\Phi < 0$), so the conclusion of Proposition \ref{thm:min} fails and the restriction $\mu < p^2/N$ there is optimal.
\item The constant $\beta$ in Proposition \ref{thm:min} cannot exceed $(1 - \mu N/p^2)/2p$, which is the value our proof produces in the limit in the model case $f(x,t) = \lambda\, h(t)$ (see Remark \ref{rem:beta}).
\item For $\mu > p^2/N$, the boundedness of Palais-Smale sequences fails as well since $\Phi$ is then unbounded from below along the rays $\set{su_k}$ in the manner just described, so the restriction in Theorem \ref{thm:PS} is optimal as well.
\end{enumroman}
\end{remark}

\begin{remark} \label{rem:sen}
For $p = 2$, the restriction $\mu < p^2/N = 4/N$ is also necessary for the existence of nontrivial bounded solutions of the model problem. Indeed, Sen \cite[Corollary 1.4]{Sen} has recently proved, by means of a Pohozaev identity for the logarithmic Laplacian $L_{\Delta_2}$, that if $\Omega$ is a bounded domain of class $C^{1,1}$ that is strictly star-shaped and $\mu > 4/N$, then the problem
\[
\left\{\begin{aligned}
L_{\Delta_2} u & = \mu\, u \ln |u| && \text{in } \Omega\\[7.5pt]
u & = 0 && \text{in } \R^N \setminus \Omega
\end{aligned}\right.
\]
has no nontrivial bounded weak solution. This is problem \eqref{P} with $p = 2$, $\alpha = \mu$, and $f \equiv 0$. Thus the nonexistence of \cite{Sen} complements Theorems \ref{thm:exist} and \ref{thm:mult}, and Remark \ref{rem:sharp}, on the other side of the threshold. The borderline value $\mu = 4/N$ is left open in \cite{Sen}, and is the value at which Theorem \ref{thm:borderline} shows that compactness fails (see also Section \ref{subsec:survives} $(iv)$). The case $p \ne 2$ is open as well. We note that Theorem \ref{thm:Linfty} gives no information when $\mu > p^2/N$, so it cannot be used to remove the boundedness assumption in \cite[Corollary 1.4]{Sen}.
\end{remark}

\section{The Palais-Smale condition} \label{sec:PS}

\subsection{A Brezis-Lieb lemma for the critical Orlicz function}

\begin{lemma} \label{lem:BL}
Let $\Omega \subset \R^N$ be a bounded Lipschitz domain and let $p \in (1,\infty)$.
\begin{enumroman}
\item For all $a, b \in \R$ and $\tau \in (0,1)$,
    \[
    \varphi(a + b) \le (1 - \tau)^{-p}\, \varphi(a) + \tau^{-p}\, \varphi(b).
    \]
\item If $\seq{u_j}$ is bounded in $\X$ with $u_j \to u$ a.e.\! in $\Omega$ and $w_j = u_j - u$, then
    \begin{gather}
    \label{BL-phi} \int_\Omega \varphi(u_j)\, dx = \int_\Omega \varphi(u)\, dx + \int_\Omega \varphi(w_j)\, dx + \o(1),\\[5pt]
    \label{BL-log} \int_\Omega |u_j|^p \ln |u_j|\, dx = \int_\Omega |u|^p \ln |u|\, dx + \int_\Omega |w_j|^p \ln |w_j|\, dx + \o(1),\\[5pt]
    \label{BL-g} \int_\Omega u_j\halfthin \gma(u_j)\, dx = \int_\Omega u\halfthin \gma(u)\, dx + \mu \int_\Omega |w_j|^p \ln |w_j|\, dx + \o(1).
    \end{gather}
\end{enumroman}
\end{lemma}

\begin{proof}
$(i)$ Writing $a + b = (1 - \tau)\, a/(1 - \tau) + \tau b/\tau$, this is immediate from the convexity of $\varphi$ and Lemma \ref{lem:orlicz} $(i)$.

$(ii)$ By $(i)$,
\begin{equation} \label{BL-1}
\varphi(a + b) - \varphi(a) \le [(1 - \tau)^{-p} - 1]\, \varphi(a) + \tau^{-p} \varphi(b).
\end{equation}
Replacing $a$ and $b$ in this inequality with $a + b$ and $-b$, respectively, and combining with $(i)$ gives
\begin{multline} \label{BL-2}
\varphi(a) - \varphi(a + b) \le [(1 - \tau)^{-p} - 1]\, \varphi(a + b)
+ \tau^{-p}\, \varphi(b)\\[5pt]
\le [(1 - \tau)^{-p} - 1](1 - \tau)^{-p}\, \varphi(a) + (1 - \tau)^{-p}\, \tau^{-p}\, \varphi(b).
\end{multline}
Combining \eqref{BL-1} and \eqref{BL-2} gives
\[
\abs{\varphi(a + b) - \varphi(a)} \le \eps(\tau)\, \varphi(a) + C_\tau\, \varphi(b),
\]
where
\[
\eps(\tau) = [(1 - \tau)^{-p} - 1](1 - \tau)^{-p} \to 0 \hquad \text{as } \tau \to 0^+
\]
and $C_\tau = (1 - \tau)^{-p}\, \tau^{-p}$. So for any $\eps > 0$, there exists $C_\eps > 0$ such that
\[
\abs{\varphi(a + b) - \varphi(a)} \le \eps\, \varphi(a) + C_\eps\, \varphi(b) \quad \forall a, b \in \R.
\]
Since
\[
\int_\Omega \varphi(u)\, dx < \infty, \qquad \sup_j \int_\Omega \varphi(w_j)\, dx < \infty
\]
by Lemma \ref{lem:orlicz} $(iii)$, \eqref{BL-phi} now follows from the Brezis-Lieb lemma (see \cite{MR699419}).

We have $|t|^p \ln |t| = \varphi(t) - \vartheta(t)$, where $\vartheta(t) = |t|^p \ln\halfthin (1 + e/|t|)$ for $t \ne 0$ and $\vartheta(0) = 0$. Since $\Omega$ is bounded and $\vartheta$ is continuous and satisfies $0 \le \vartheta(t) \le C\, (|t|^p + 1)$ for some constant $C > 0$ and all $t \in \R$, $v \mapsto \int_\Omega \vartheta(v)\, dx$ is continuous on $L^p(\Omega)$. So $\int_\Omega \vartheta(u_j)\, dx \to \int_\Omega \vartheta(u)\, dx$ and $\int_\Omega \vartheta(w_j)\, dx \to 0$ by Lemma \ref{lem:conv} $(i)$, which together with \eqref{BL-phi} gives \eqref{BL-log}.

Since $\lplus = \ln + \lminus$,
\[
t\halfthin \gma(t) = \mu\, |t|^p \ln |t| + (\mu - \alpha)\, |t|^p \lminus |t|,
\]
and
\[
\int_\Omega |u_j|^p \lminus |u_j|\, dx \to \int_\Omega |u|^p \lminus |u|\, dx
\]
by \eqref{lnminus}, so \eqref{BL-g} follows from \eqref{BL-log}.
\end{proof}

\subsection{Splitting of the energy form}

\begin{lemma} \label{lem:E-split}
If $\seq{u_j}$ is bounded in $\X$ with $u_j \to u$ a.e.\! in $\Omega$ and $w_j = u_j - u$, then
\begin{equation} \label{seminorm-split}
\norm{u_j}^p = \norm{u}^p + \norm{w_j}^p + \o(1)
\end{equation}
and
\begin{equation} \label{E-split}
\E(u_j,u_j) = \E(u,u) + \E(w_j,w_j) + \o(1).
\end{equation}
\end{lemma}

\begin{proof}
An argument similar to that in the proof of \cite[Lemma 3.2]{MR3458311} gives \eqref{seminorm-split}. For $v \in \X$,
\[
\E(v,v) = \dualp{\Ap[v]}{v} = (\Ap'v,v) + (\Ap''v,v) = \half \norm{v}^p + (\Ap''v,v)
\]
by \eqref{Aprime}. This together with \eqref{seminorm-split} gives
\[
\E(u_j,u_j) = \E(u,u) + \half \norm{w_j}^p + \o(1)
\]
since $(\Ap''u_j,u_j) \to (\Ap''u,u)$ by Lemma \ref{lem:conv} $(i)$ and $(iii)$. Since $\pnorm{w_j} \to 0$, \eqref{E-vs-norm} gives
\[
\half \norm{w_j}^p = \E(w_j,w_j) + \o(1),
\]
so \eqref{E-split} follows.
\end{proof}

\subsection{Boundedness of Palais-Smale sequences}

\begin{lemma} \label{lem:bounded}
Assume \ref{f1}--\ref{f3}. Then every sequence $\seq{u_j} \incl \X$ such that $\Phi(u_j) = \O(1)$ and $\dualp{\Phi'(u_j)}{u_j} = \o(\norm{u_j})$ is bounded in $\X$. In particular, every Palais-Smale sequence of $\Phi$ is bounded.
\end{lemma}

\begin{proof}
Since $\Phi(u_j) = \O(1)$,
\begin{equation} \label{bdd-1}
\frac{1}{p}\, \E(u_j,u_j) = \int_\Omega F(x,u_j)\, dx + \int_\Omega \Gma(u_j)\, dx + \O(1).
\end{equation}
By \eqref{growth-f},
\[
\int_\Omega F(x,u_j)\, dx \le \frac{\eps}{p} \int_\Omega |u_j|^p \abs{\ln |u_j|} dx + L_\eps \vol{\Omega},
\]
and
\[
\int_\Omega \Gma(u_j)\, dx \le \frac{\mu}{p} \int_\Omega |u_j|^p \lplus |u_j|\, dx
\]
by \eqref{bdd-3}, which holds for every $u \in \X$, so \eqref{bdd-1} gives
\begin{equation} \label{bdd-4}
\E(u_j,u_j) \le (\mu + \eps) \int_\Omega |u_j|^p \abs{\ln |u_j|} dx + \O(1).
\end{equation}
Fixing $\eps > 0$ so small that $(\mu + \eps)\, N/p^2 < 1$, which is possible since $\mu < p^2/N$, and combining \eqref{bdd-4} with Lemma \ref{lem:log} $(b)$ and \eqref{E-vs-norm} gives
\begin{equation} \label{bdd-2}
\norm{u_j}^p \le C\, (\pnorm{u_j}^p |\!\ln \pnorm{u_j}\!| + \pnorm{u_j}^p + 1)
\end{equation}
for some constant $C > 0$. By \eqref{H-identity},
\begin{equation} \label{Lp-bound}
\frac{\mu - \delta}{p^2} \pnorm{u_j}^p + a_0 \le \Phi(u_j) - \frac{1}{p} \dualp{\Phi'(u_j)}{u_j} = \O(1) + \o(\norm{u_j}).
\end{equation}
Since $p > 1$ and $\mu > \delta$, the conclusion follows from \eqref{bdd-2} and \eqref{Lp-bound}.
\end{proof}

\subsection{Proof of Theorem \ref{thm:PS}}

\begin{proof}[Proof of Theorem \ref{thm:PS}]
Let $c \in \R$ and let $\seq{u_j} \incl \X$ satisfy $\Phi(u_j) \to c$ and $\Phi'(u_j) \to 0$ in $\X^\ast$. By Lemma \ref{lem:bounded}, $\seq{u_j}$ is bounded, so after passing to a subsequence we may assume $u_j \wto u$ in $\X$. Since $\X \hookrightarrow L^p(\Omega)$ is compact, $u_j \to u$ in $L^p(\Omega)$ and hence a.e.\! in $\Omega$ for a further subsequence. Then
\[
\dualp{\Phi'(u)}{v} = \lim_j \dualp{\Phi'(u_j)}{v} = 0 \quad \forall v \in \X
\]
by Lemma \ref{lem:conv}, so $\Phi'(u) = 0$.

By \eqref{E-split} and \eqref{BL-g}, and since
\begin{equation} \label{f-limit}
\int_\Omega u_j\halfthin f(x,u_j)\, dx \to \int_\Omega uf(x,u)\, dx
\end{equation}
by Lemma \ref{lem:conv} $(v)$,
\[
\dualp{\Phi'(u_j)}{u_j} = \dualp{\Phi'(u)}{u} + \E(w_j,w_j) - \mu \int_\Omega |w_j|^p \ln |w_j|\, dx + \o(1),
\]
where $w_j = u_j - u \to 0$ in $L^p(\Omega)$. Since $\dualp{\Phi'(u_j)}{u_j} = \o(1)$ and $\dualp{\Phi'(u)}{u} = 0$, this gives
\begin{equation} \label{step2}
\E(w_j,w_j) = \mu \int_\Omega |w_j|^p \ln |w_j|\, dx + \o(1),
\end{equation}
and
\[
\int_\Omega |w_j|^p \ln |w_j|\, dx \le \frac{N}{p^2}\, \E(w_j,w_j) + \o(1)
\]
by Lemma \ref{lem:log} $(a)$, so
\[
\left(1 - \frac{\mu N}{p^2}\right) \E(w_j,w_j) \le \o(1).
\]
Since $\mu < p^2/N$ and $\E(w_j,w_j) = \half \norm{w_j}^p + \o(1)$ by \eqref{E-vs-norm}, it follows that $\norm{w_j} \to 0$, i.e., $u_j \to u$ in $\X$.
\end{proof}

\begin{remark}
The level $c$ is never used, and the restriction $\mu < p^2/N$ enters only at the last step, through the same sharp constant that governs Lemma \ref{lem:bounded}, which is optimal by Remark \ref{rem:sharp} $(iii)$. The borderline value $\mu = p^2/N$, which neither Remark \ref{rem:sharp} nor the argument above covers, is settled in Section \ref{sec:border}. There the last step degenerates into an identity, and Theorem \ref{thm:PS} genuinely fails.
\end{remark}

\section{The borderline case \texorpdfstring{$\mu = p^2/N$}{mu = p2/N}} \label{sec:border}

Remark \ref{rem:sharp} shows that Theorem \ref{thm:PS} and Proposition \ref{thm:min} fail for $\mu > p^2/N$. The borderline value itself is not covered by that argument, and we settle it here. Throughout this section
\[
f \equiv 0, \qquad \alpha = \mu = \frac{p^2}{N},
\]
so that $\gma(u) = \mu\, h(u)\halfthin \ln |u|$ and $\Gma = G_\mu$ in the notation of
\eqref{Gpieces}.
Then \eqref{P} is the model problem $L_{\Delta_p} u = \mu\, h(u)\halfthin \ln |u|$ of
Corollary \ref{cor:model} and, by \eqref{functional}, \eqref{Gexplicit}, and
\eqref{derivative},
\begin{equation} \label{border-functional}
p\, \Phi(u) = \E(u,u) - \mu \int_\Omega |u|^p \ln |u|\, dx + \frac{\mu}{p}\, \pnorm{u}^p
\end{equation}
and
\begin{equation} \label{border-derivative}
\dualp{\Phi'(u)}{v} = \E(u,v) - \mu \int_\Omega h(u)\halfthin \ln |u|\, v\, dx.
\end{equation}
The conclusion is that Theorem \ref{thm:PS} fails, and fails in a way that leaves
no room for a local substitute. The profiles that destroy compactness carry
{\em zero energy}, so there is no interval of levels on which a Brezis-Nirenberg
type local Palais-Smale condition could hold. Theorems \ref{thm:neutral} and
\ref{thm:border} below are parts $(ii)$ and $(i)$ of Theorem
\ref{thm:borderline}.

\subsection{Where the proof degenerates} \label{subsec:degenerate}

Write $\theta = 1 - \mu N/p^2$, so that $\theta = 0$ at the borderline. Two steps
of Section \ref{sec:PS} use $\theta > 0$, and they degenerate differently.

In Lemma \ref{lem:bounded} one arrives at
$\theta_\eps\, \E(u_j,u_j) \le \dotsb$ with
$\theta_\eps = 1 - (\mu + \eps) N/p^2$ and concludes since $\theta_\eps > 0$. At
$\mu = p^2/N$ one has $\theta_\eps = - \eps N/p^2 < 0$. Using the sharp form Lemma
\ref{lem:log} $(a)$ instead, which is legitimate here since $f \equiv 0$ and no $\eps$
is needed, the relation $\dualp{\Phi'(u_j)}{u_j} = \o(\norm{u_j})$ reads
\[
\E(u_j,u_j) = \mu \int_\Omega |u_j|^p \ln |u_j|\, dx + \frac{\mu}{p}\, \pnorm{u_j}^p
+ \o(\norm{u_j}),
\]
and Lemma \ref{lem:log} $(a)$ turns this into
\[
\E(u_j,u_j) \le \E(u_j,u_j) + \mu \pnorm{u_j}^p \ln \pnorm{u_j}
+ \Big(\frac{\mu Nk_0}{p^2} + \frac{\mu}{p}\Big) \pnorm{u_j}^p + \o(\norm{u_j}),
\]
so {\em the term in $\E$ cancels identically} and nothing is learned about
$\norm{u_j}$. This is no accident (see Remark \ref{rem:orbit}).

The essential degeneration is in the last step of the proof of Theorem \ref{thm:PS}. Let $\seq{u_j}$ be a bounded Palais-Smale
sequence at a level $c$, let $u_j \wto u$ and $w_j = u_j - u$, so that
$\pnorm{w_j} \to 0$ by the compactness of the embedding. The earlier steps do not use the value of
$\mu$ and give $\Phi'(u) = 0$ and \eqref{step2}. The last step feeds \eqref{step2} into
Lemma \ref{lem:log} $(a)$. Discarding the nonpositive term
$\mu \pnorm{w_j}^p \ln \pnorm{w_j}$ and using
$\E(w_j,w_j) = \half \norm{w_j}^p + \o(1)$, one obtains
\begin{equation} \label{step3}
\half \norm{w_j}^p \le \frac{\mu N}{p^2} \cdot \half \norm{w_j}^p + \o(1),
\quad\text{i.e.}\quad \frac{\theta}{2}\, \norm{w_j}^p \le \o(1).
\end{equation}
For $\theta > 0$ this forces $\norm{w_j} \to 0$. At $\theta = 0$ it reads
$0 \le \o(1)$, which carries no information about $\lim \norm{w_j}^p$.

\begin{remark} \label{rem:algebra}
The contrast with the power-critical case is purely algebraic. For
$- \Delta u = \lambda u + |u|^{2^\ast - 2} u$ the two steps give
$\norm[2]{\nabla w_j}^2 = \norm[2^\ast]{w_j}^{2^\ast} + \o(1) =: \ell + \o(1)$,
and the Sobolev inequality $S \norm[2^\ast]{w_j}^2 \le \norm[2]{\nabla w_j}^2$
yields $S\, \ell^{2/2^\ast} \le \ell$, whence $\ell = 0$ or $\ell \ge S^{N/2}$. The
dichotomy comes from the gap between the exponents $2$ and $2^\ast$. Here both
sides of \eqref{logsob} are $p$-homogeneous, the critical nonlinearity
$h(t)\halfthin \ln |t|$ being $p$-homogeneous up to a logarithm, so the analogous relation
is $\ell \le \ell$. There is no exponent gap, hence no quantum, hence no
threshold.
\end{remark}

That \eqref{step3} cannot be repaired by sharpening constants is best seen through
the {\em deficit functional} of \eqref{logsob},
\begin{equation} \label{deficit}
\mathcal Q(w) := \frac{N}{p^2}\, \E(w,w) + \pnorm{w}^p \ln \pnorm{w}
+ \frac{Nk_0}{p^2}\, \pnorm{w}^p - \int_\Omega |w|^p \ln |w|\, dx \ \ge\ 0,
\end{equation}
which is nonnegative precisely by Lemma \ref{lem:log} $(a)$.

\subsection{Scaling} \label{subsec:scaling}

For $r > 0$ and $\phi : \R^N \to \R$ put $(T_r \phi)(x) = r^{N/p} \phi(rx)$, so
that $T_r$ maps functions supported in $D$ to functions supported in $D/r$ and
$T_r^{-1} = T_{1/r}$. The following identities are the bilinear form of
\eqref{scaling}.

\begin{lemma} \label{lem:scaling}
Let $r \ge 1$, let $\phi \in C_c^\infty(\R^N)$, and let $\psi \in X^p_0(D)$ for a
bounded domain $D$. Then
\begin{enumroman}
\item $\pnorm{T_r \phi} = \pnorm{\phi}$ and $\displaystyle \int_{\R^N} h(T_r \phi)\, T_r \psi\, dx = \int_{\R^N} h(\phi)\, \psi\, dx$,
\item $\E(T_r \phi,T_r \psi) = \E(\phi,\psi) + p\, (\ln r) \displaystyle \int_{\R^N} h(\phi)\, \psi\, dx$,
\item $\displaystyle \int_{\R^N} h(T_r \phi)\halfthin \ln \abs{T_r \phi}\, T_r \psi\, dx = \int_{\R^N} h(\phi)\halfthin \ln |\phi|\, \psi\, dx + \frac{N}{p}\, (\ln r) \int_{\R^N} h(\phi)\, \psi\, dx$,
\item $\norm{T_r^{-1} \psi} \le \norm{\psi}$.
\end{enumroman}
\end{lemma}

\begin{proof}
Parts $(i)$ and $(iii)$ follow by the substitution $\xi = rx$, using
\[
h(T_r\phi)(x)\, T_r\psi(x) = r^N\, h(\phi)(rx)\, \psi(rx), \qquad
\ln \abs{T_r \phi(x)} = \ln |\phi(rx)| + \frac{N}{p}\, \ln r.
\]
For $(ii)$, the same substitution leaves the integrand of each of the two double
integrals in the expression for $\E$ in Section \ref{sec:prelim} invariant, since the
factors $r^{-2N}$ from $dydx$, $r^N$ from $|x-y|^{-N}$, and $r^N$ from
$h(T_r\phi(x) - T_r\phi(y))\,(T_r\psi(x) - T_r\psi(y))$ cancel, while mapping
$\set{|x-y| \le 1}$ onto $\set{|\xi - \eta| \le r}$. Writing
\begin{align*}
A(\xi,\eta) & = \frac{C_{N,\halfthin p}}{2}\, \frac{h(\phi(\xi) - \phi(\eta))\, (\psi(\xi) - \psi(\eta))}{|\xi - \eta|^N},\\[5pt]
B(\xi,\eta) & = \frac{C_{N,\halfthin p}}{2}\, \frac{h(\phi(\xi))\, \psi(\xi) + h(\phi(\eta))\, \psi(\eta)}{|\xi - \eta|^N},
\end{align*}
we therefore have
\[
\E(T_r \phi,T_r \psi) = \iint\limits_{|\xi - \eta| \le r} A
+ \iint\limits_{|\xi - \eta| \ge r} \big[A - B\big] + \rho_N(p) \int_{\R^N} h(\phi)\, \psi\, dx,
\]
which is the same expression with $r$ replaced by $1$ plus
$\iint_{1 < |\xi - \eta| \le r} B$. Since $B$ is symmetric in $(\xi,\eta)$, as is
the annulus,
\[
\iint\limits_{1 < |\xi - \eta| \le r} B
= C_{N,\halfthin p} \iint\limits_{1 < |\xi - \eta| \le r} \frac{h(\phi(\xi))\, \psi(\xi)}{|\xi - \eta|^N}\, d\eta\, d\xi
= C_{N,\halfthin p}\, \omega_N\, (\ln r) \int_{\R^N} h(\phi)\, \psi\, dx.
\]
Taking $\psi = \phi$ and comparing with
\eqref{scaling}, applied with $r$ replaced by $1/r$, identifies
$C_{N,\halfthin p}\, \omega_N = p$ and gives $(ii)$. For $(iv)$, writing
$\widetilde{\psi} = T_r^{-1} \psi$, the substitution $x = r\xi$, $y = r\eta$ in
\[
\norm{\widetilde{\psi}}^p = C_{N,\halfthin p} \iint\limits_{|x-y| \le 1} \frac{\abs{\widetilde{\psi}(x) - \widetilde{\psi}(y)}^p}{|x-y|^N}\, dydx
\]
gives, since $\widetilde{\psi}(r\xi) = r^{-N/p} \psi(\xi)$ and the three factors
$r^{-N}$, $r^{-N}$, $r^{2N}$ cancel,
\[
\norm{\widetilde{\psi}}^p = C_{N,\halfthin p} \iint\limits_{|\xi - \eta| \le 1/r} \frac{|\psi(\xi) - \psi(\eta)|^p}{|\xi - \eta|^N}\, d\eta d\xi
\ \le\ \norm{\psi}^p
\]
since $1/r \le 1$.
\end{proof}

\begin{remark} \label{rem:orbit}
Let $\mu = p^2/N$, so that $\mu N/p = p$. Taking $\phi = \psi = u$ in $(i)$--$(iii)$
and inserting into \eqref{border-functional}, the two terms in $\ln r$ cancel and
\begin{equation} \label{orbit}
\Phi\big(T_r u\big) = \Phi(u), \qquad
\dualp{\Phi'(T_r u)}{T_r v} = \dualp{\Phi'(u)}{v} \qquad \forall\, r \ge 1,
\end{equation}
for every $u \in C_c^\infty(\Omega)$ and $v \in \X$. Thus at the borderline
$\Phi$ is {\em exactly invariant} along the inward dilation orbits, which remain
in $\X$ and along which $\norm{T_r u}^p \sim 2p\, (\ln r) \pnorm{u}^p \to \infty$
by \eqref{E-vs-norm}. The level sets of $\Phi$ are therefore unbounded, which is
why no boundedness statement for Palais-Smale sequences can be expected, and the
non-compact group in \eqref{orbit} is the source of everything in this section. For
$\mu \ne p^2/N$ the cancellation fails and \eqref{orbit} becomes
$p\, \Phi(T_r u) = p\, \Phi(u) + \big(\mu N/p - p\big)(\ln r) \pnorm{u}^p$, which
is Remark \ref{rem:sharp} in disguise. Note also that the perturbation
$f(x,t) = \lambda\, h(t)$ of Corollary \ref{cor:model} is itself invariant, since
$\pnorm{T_r u} = \pnorm{u}$ by $(i)$. The lower order term that breaks the
invariance of the critical equation in the Brezis-Nirenberg problem is thus
powerless here.
\end{remark}

\begin{lemma} \label{lem:Q}
$\mathcal Q$ is $p$-homogeneous, $\mathcal Q(tw) = |t|^p\, \mathcal Q(w)$, and
invariant under the dilations $w \mapsto T_r w$ of Lemma \ref{lem:scaling}.
Moreover, at $\mu = p^2/N$, every bounded Palais-Smale sequence satisfies
$\mathcal Q(w_j) \to 0$, where $w_j = u_j - u$.
\end{lemma}

\begin{proof}
Both invariances are immediate from Lemma \ref{lem:scaling} $(i)$--$(ii)$ with
$\phi = \psi = w$. Under $w \mapsto tw$ the two terms $\pnorm{w}^p \ln |t|$
produced by $\pnorm{tw}^p \ln \pnorm{tw}$ and by $\int |tw|^p \ln |tw|$ cancel, and
under $w \mapsto T_r w$ the terms $\frac{N}{p^2} \cdot p\, (\ln r) \pnorm{w}^p$ and
$\frac{N}{p}\, (\ln r) \pnorm{w}^p$ cancel. For the last assertion, \eqref{step2}
and $\E(w_j,w_j) = \half \norm{w_j}^p + \o(1)$ give
\[
\frac{N}{p^2}\, \E(w_j,w_j) - \int_\Omega |w_j|^p \ln |w_j|\, dx = \o(1),
\]
while $\pnorm{w_j}^p \ln \pnorm{w_j} \to 0$ and $\pnorm{w_j}^p \to 0$.
\end{proof}

So at the borderline the escaping part of any bounded Palais-Smale sequence is an
asymptotically extremal sequence for \eqref{logsob}, and since $\mathcal Q$ is
invariant under the non-compact two-parameter group of Lemma \ref{lem:Q}, such
sequences exist with $\norm{w_j}$ bounded away from $0$. Indeed, for the
concentrating family \eqref{bubble},
\[
\mathcal Q(u_k) = \frac{\mathcal Q(u)}{\ln k} \to 0,
\qquad \norm{u_k}^p \to 2p \pnorm{u}^p > 0.
\]
The two theorems below show that this is exactly what happens.

\subsection{Bubbles are energy-neutral}

\begin{theorem} \label{thm:neutral}
Let $\mu = p^2/N$, $f \equiv 0$, and let $\seq{u_j} \incl \X$ be a {\em bounded}
Palais-Smale sequence for $\Phi$ at a level $c$. Then, after passing to a
subsequence, $u_j \wto u$ in $\X$ with $\Phi'(u) = 0$ and
\[
c = \Phi(u).
\]
In particular, if $c$ is not a critical value of $\Phi$, then $\Phi$ has no bounded
Palais-Smale sequence at the level $c$ at all.
\end{theorem}

\begin{proof}
Since $\seq{u_j}$ is bounded, we may assume $u_j \wto u$ in $\X$ and, by the
compactness of the embedding, $u_j \to u$ in $L^p(\Omega)$ and a.e.\! in $\Omega$. Put
$w_j = u_j - u$, so $\pnorm{w_j} \to 0$. The first step of the proof of Theorem
\ref{thm:PS} does not use the value of $\mu$ and gives $\Phi'(u) = 0$. By Lemma
\ref{lem:E-split} and \eqref{BL-log},
\[
\E(u_j,u_j) = \E(u,u) + \half \norm{w_j}^p + \o(1),
\]
\[
\int_\Omega |u_j|^p \ln |u_j|\, dx = \int_\Omega |u|^p \ln |u|\, dx
+ \int_\Omega |w_j|^p \ln |w_j|\, dx + \o(1),
\]
while $\pnorm{u_j} \to \pnorm{u}$. Inserting these into
\eqref{border-functional},
\[
p\, \Phi(u_j) = p\, \Phi(u)
+ \Big[\half \norm{w_j}^p - \mu \int_\Omega |w_j|^p \ln |w_j|\, dx\Big] + \o(1)
= p\, \Phi(u) + \o(1)
\]
by \eqref{step2}. Hence $c = \lim_j \Phi(u_j) = \Phi(u)$.
\end{proof}

The bracket above is the energy carried by the escaping part, and Theorem
\ref{thm:neutral} says that it vanishes identically. Note that \eqref{step2} holds
for every $\mu$. What is special about $\mu = p^2/N$ is that \eqref{step3} no
longer forces $\norm{w_j} \to 0$, so the bracket may be $\o(1)$ with
$\norm{w_j} \not\to 0$. In the power-critical case the corresponding bracket equals
$\frac{1}{N}\, \ell \ge \frac{1}{N}\, S^{N/2}$, and the local Palais-Smale
condition holds below that quantum. Here it is $0$, whatever the size of the
escaping part.

\subsection{Failure of the Palais-Smale condition}

Write
\begin{equation} \label{Aop}
\dualp{\A u}{\psi} := \E(u,\psi) - \mu \int_{\R^N} h(u)\halfthin \ln |u|\, \psi\, dx,
\end{equation}
so that $\dualp{\Phi'(v)}{w} = \dualp{\A v}{w}$ for $v, w \in \X$ by
\eqref{border-functional}. The point of the next lemma is that for $u$ smooth and
compactly supported the right-hand side of \eqref{Aop} is controlled
{\em uniformly over all bounded domains} $D$ in which the test function may live.
This is what makes the dilations of Lemma \ref{lem:scaling} usable.

\begin{lemma} \label{lem:bound}
Let $u \in C_c^\infty(\R^N)$. There is a constant $C_u > 0$, depending only on
$u$, $N$, and $p$, such that
\[
\abs{\dualp{\A u}{\psi}} \le C_u\halfthin (\norm{\psi} + \pnorm{\psi})
\quad \text{for every bounded } D \text{ and every } \psi \in X^p_0(D).
\]
\end{lemma}

\begin{proof}
Let $K = \mathrm{supp}\, u$. We estimate the four terms of \eqref{Aop} separately,
using the expression for $\E$ in Section \ref{sec:prelim}.

For the first double integral, H\"{o}lder's inequality on $(\Sigma,d\sigma)$ of
\eqref{Sigma}, together with $\int_\Sigma |h(U)|^{p'} d\sigma = \norm{u}^p$,
gives a bound $\half \norm{u}^{p-1} \norm{\psi}$.

For the second, observe that, $h$ being odd,
\begin{multline*}
h(U)\, \big(\psi(x) - \psi(y)\big) - h(u(x))\, \psi(x) - h(u(y))\, \psi(y)\\[5pt]
= \big[h(u(x) - u(y)) - h(u(x))\big] \psi(x)
+ \big[h(u(y) - u(x)) - h(u(y))\big] \psi(y),
\end{multline*}
a sum of two terms interchanged by $(x,y) \mapsto (y,x)$. Since the domain
$\set{|x-y| \ge 1}$ and the kernel $|x-y|^{-N}$ are symmetric, the second double
integral therefore equals
\[
C_{N,\halfthin p} \iint\limits_{|x - y| \ge 1} \frac{\big[h(u(x) - u(y)) - h(u(x))\big]\, \psi(x)}{|x-y|^N}\, dydx,
\]
and the bracket vanishes unless $u(y) \ne 0$, i.e., unless $y \in K$. By the
elementary inequality
$\abs{h(a) - h(a - b)} \le c_p\big(|b|^{p-1}
+ \mathbf 1_{\set{p > 2}} |b|\, |a|^{p-2}\big)$ of \cite{MR5039463}, applied
with $a = u(x)$ and $b = u(y)$, this is at most
\begin{multline*}
c_p \int_K |u(y)|^{p-1} \Big(\int_{\R^N} |\psi(x)|\, j(x-y)\, dx\Big) dy\\[5pt]
+ c_p \mathbf 1_{\set{p > 2}} \int_K |u(y)| \Big(\int_K |u(x)|^{p-2} |\psi(x)|\, j(x-y)\, dx\Big) dy,
\end{multline*}
where $j(z) = C_{N,\halfthin p} |z|^{-N} \mathbf 1_{\set{|z| \ge 1}}$. In the first inner
integral,
\[
\int_{\R^N} |\psi(x)|\, j(x - y)\, dx \le \norm[L^{p'}\!(\R^N)]{j} \pnorm{\psi},
\]
\[
\norm[L^{p'}]{j}^{p'} = C_{N,\halfthin p}^{p'}\, \omega_N \int_1^\infty s^{N - 1 - Np'}\, ds < \infty
\]
since $p' > 1$. In the second, $j \le C_{N,\halfthin p}$ on $\set{|z| \ge 1}$ and
\[
\int_K |u|^{p-2} |\psi|\, dx \le \norm[L^{p'}\!(K)]{|u|^{p-2}} \pnorm{\psi}.
\]
Both bounds are multiples of $\pnorm{\psi}$ with constants depending only on $u$, $N$, and $p$,
and in particular not on $D$.

The remaining two terms of \eqref{Aop} are bounded by
\[
\abs{\rho_N(p)} \pnorm{u}^{p-1} \pnorm{\psi}
\qquad \text{and} \qquad
\mu \norm[L^{p'}]{\,|u|^{p-1} \ln |u|\,} \pnorm{\psi},
\]
the latter being finite since $|u|^{p-1} \abs{\ln |u|}$ is bounded and supported
in $K$.
\end{proof}

\begin{theorem} \label{thm:border}
Let $\mu = p^2/N$ and $f \equiv 0$. Then $\Phi$ does not satisfy the \PS{0}
condition. More precisely, let $B_\sigma(0) \incl \Omega$, let
$u \in C_c^\infty(B_\sigma(0)) \setminus \set{0}$, and let $\seq{u_k}$ be the
concentrating family \eqref{bubble}. Then
\[
\Phi(u_k) \to 0, \qquad \norm[\X^\ast]{\Phi'(u_k)} \to 0,
\]
\[
u_k \wto 0 \ \text{ in } \X, \qquad \norm{u_k}^p \to 2p \pnorm{u}^p > 0,
\]
so that $\seq{u_k}$ is a Palais-Smale sequence at the level $0$ with no convergent
subsequence.
\end{theorem}

\begin{proof}
Set
\[
\alpha_k = (\ln k)^{-1/p}, \qquad v_k = T_k u, \qquad u_k = \alpha_k v_k,
\]
which is \eqref{bubble}. Since $\mathrm{supp}\, u_k \incl B_{\sigma/k}(0) \incl
\Omega$ and $u_k$ is smooth, $u_k \in \X$.

{\em Step 1. The level and the norm.} By Lemma \ref{lem:scaling} with
$\phi = \psi = u$ and $r = k$,
\[
\E(v_k,v_k) = \E(u,u) + p\, (\ln k) \pnorm{u}^p, \qquad \pnorm{v_k} = \pnorm{u},
\]
\[
\int_\Omega |v_k|^p \ln |v_k|\, dx = \int_\Omega |u|^p \ln |u|\, dx
+ \frac{N}{p}\, (\ln k) \pnorm{u}^p.
\]
Hence, using $\mu N/p = p$ and $\ln \alpha_k = - \frac{1}{p} \ln \ln k$, the two
terms in $\ln k$ cancel in \eqref{border-functional} and
\begin{equation} \label{level}
p\, \Phi(u_k) = \alpha_k^p \Big[\gamma + \frac{\mu}{p}\, \big(1 + \ln \ln k\big) \pnorm{u}^p\Big]
= \frac{1}{\ln k} \Big[\gamma + \frac{\mu}{p}\, \big(1 + \ln \ln k\big) \pnorm{u}^p\Big]
\to 0,
\end{equation}
where $\gamma := \E(u,u) - \mu \int_\Omega |u|^p \ln |u|\, dx$. Moreover
$\pnorm{u_k}^p = \pnorm{u}^p/\ln k \to 0$, so $u_k \to 0$ in $L^p(\Omega)$ and
therefore $u_k \wto 0$ in $\X$, while
\[
\E(u_k,u_k) = \alpha_k^p\, \E(v_k,v_k) = \frac{\E(u,u)}{\ln k} + p \pnorm{u}^p
\to p \pnorm{u}^p,
\]
whence $\norm{u_k}^p \to 2p \pnorm{u}^p > 0$ by \eqref{E-vs-norm}.

{\em Step 2. The derivative.} Let $w \in \X$ with $\norm{w} \le 1$ and put
$\widetilde{w} = T_k^{-1} w \in X^p_0(k\Omega)$, so that $w = T_k \widetilde{w}$. By Lemma
\ref{lem:scaling} applied with $\phi = u$, $\psi = \widetilde{w}$ and $r = k$, and by
the $(p-1)$-homogeneity of $\E(\cdot,v)$ and of $h$,
\begin{align*}
\E(u_k,w) & = \alpha_k^{p-1} \Big[\E(u,\widetilde{w})
+ p\, (\ln k) \int_{\R^N} h(u)\, \widetilde{w}\, dx\Big],\\[5pt]
\mu \int_{\R^N} h(u_k)\halfthin \ln |u_k|\, w\, dx
& = \mu\, \alpha_k^{p-1} \Big[\int_{\R^N} h(u)\halfthin \ln |u|\, \widetilde{w}\, dx\\
& \qquad\qquad
+ \Big(\frac{N}{p}\, \ln k + \ln \alpha_k\Big) \int_{\R^N} h(u)\, \widetilde{w}\, dx\Big].
\end{align*}
Since $\mu N/p = p$, the terms in $\ln k$ cancel on subtraction and
\begin{equation} \label{derivative-formula}
\dualp{\Phi'(u_k)}{w} = \alpha_k^{p-1} \Big[\dualp{\A u}{\widetilde{w}}
+ \frac{\mu}{p}\, (\ln \ln k) \int_{\R^N} h(u)\, \widetilde{w}\, dx\Big].
\end{equation}
By Lemma \ref{lem:scaling} $(iv)$ and $(i)$, $\norm{\widetilde{w}} \le \norm{w} \le 1$
and $\pnorm{\widetilde{w}} = \pnorm{w} \le C_e$. Hence, by Lemma \ref{lem:bound} and
$\abs{\int h(u)\, \widetilde{w}\, dx} \le \pnorm{u}^{p-1} \pnorm{\widetilde{w}}$,
\[
\abs{\dualp{\Phi'(u_k)}{w}} \le \alpha_k^{p-1}
\Big[C_u\halfthin (1 + C_e) + \frac{\mu}{p}\, C_e \pnorm{u}^{p-1} \ln \ln k\Big]
\]
for every such $w$, so that for some constant $C > 0$ depending only on $u$,
\[
\norm[\X^\ast]{\Phi'(u_k)} \le \frac{C\halfthin (1 + \ln \ln k)}{(\ln k)^{(p-1)/p}} \to 0
\]
since $p > 1$.

{\em Step 3. Conclusion.} By Steps 1 and 2, $\seq{u_k}$ is a Palais-Smale sequence
at the level $0$. If a subsequence converged in $\X$, its limit would have to be
$0$ since $u_k \to 0$ in $L^p(\Omega)$, which is impossible since $\norm{u_k}^p \to 2p \pnorm{u}^p \ne
0$. Hence no subsequence converges and \PS{0} fails.
\end{proof}

\begin{remark}
The weak limit of $\seq{u_k}$ is the trivial solution and
$\Phi(u_k) \to 0 = \Phi(0)$, in accordance with Theorem \ref{thm:neutral}, i.e., the
escaping part carries no energy. Note where each ingredient is used. The dilation
$T_k$ is what makes the terms in $\ln k$ cancel, and this needs exactly
$\mu = p^2/N$. The amplitude factor $\alpha_k \to 0$ is what makes the derivative
small, at the cost of driving the level to $0$. The two scalings are the two
invariances of $\mathcal Q$ in Lemma \ref{lem:Q}. Finally, for $\mu < p^2/N$ the
family \eqref{bubble} is {\em not} a Palais-Smale sequence since
\[
\dualp{\Phi'(u_k)}{u_k} = \E(u_k,u_k) - \mu \int_\Omega |u_k|^p \ln |u_k|\, dx
- \frac{\mu}{p}\, \pnorm{u_k}^p \to p\, \theta \pnorm{u}^p > 0,
\]
so that $\norm[\X^\ast]{\Phi'(u_k)} \ge p\, \theta \pnorm{u}^p/\norm{u_k}
\not\to 0$, consistent with Theorem \ref{thm:PS}. At $\theta = 0$ this lower
bound disappears, and \eqref{derivative-formula} shows that what remains is of
size $(\ln \ln k)/(\ln k)^{(p-1)/p}$.
\end{remark}

\subsection{What survives} \label{subsec:survives}

\begin{enumroman}
\item {\em No local condition in the Brezis-Nirenberg sense.} By Theorem
\ref{thm:neutral} the escaping part of a bounded Palais-Smale sequence carries zero
energy, so there is no positive quantum below which compactness could be asserted,
and by Theorem \ref{thm:border} the condition already fails at $c = 0$. Any attempt
to run the usual argument on an interval $(0,c^\ast)$ is therefore blocked at the
source, not merely at the level of constants.

\item {\em Everything reduces to boundedness.} By Theorem \ref{thm:neutral}, if $c$
is not a critical value of $\Phi$, then $\Phi$ has no bounded Palais-Smale sequence
at the level $c$, so the quantified condition
\[
\inf \set{\norm[\X^\ast]{\Phi'(u)} : u \in \Phi^{-1}([c - \eps,c + \eps]),\
\norm{u} \le \Lambda} > 0
\]
holds for every $\Lambda$. Consequently the only
obstruction to the whole of Sections \ref{sec:exist} and \ref{sec:mult} at the
borderline is the boundedness of Palais-Smale sequences, which
\S \ref{subsec:degenerate} shows is not accessible from \eqref{logsob}, and which
Remark \ref{rem:orbit} shows cannot hold in the naive form, the level sets of
$\Phi$ being unbounded.

\item {\em The correct substitute.} What should replace \PS{c} at $\mu = p^2/N$ is
a profile decomposition. By Lemma \ref{lem:Q} the escaping part of a bounded
Palais-Smale sequence is an asymptotically extremal sequence for \eqref{logsob},
and the natural statement is that it decomposes, modulo the two-parameter group of
Lemma \ref{lem:Q}, into profiles that are extremals of \eqref{logsob}. Such a
decomposition would in particular identify those extremals, a question of
independent interest. Note that \eqref{orbit} shows the limiting problem to be
exactly dilation-invariant at $\mu = p^2/N$, the usual signature of a nontrivial
profile. A quantitative stability remainder of Bianchi-Egnell type for
\eqref{logsob}, of the form
$\mathcal Q(w) \ge c\, \mathrm{dist}(w,\mathcal M)^p$ with $\mathcal M$ the set of
extremals, would convert the boundedness of $\Phi(u_j)$ into the boundedness of
$\mathrm{dist}(u_j,\mathcal M)$, which is the correct substitute for the
boundedness of $\norm{u_j}$.

\item {\em The Nehari route fails too.} For $f \equiv 0$ one has
$\Phi(v) = \frac{\mu}{p^2} \pnorm{v}^p$ on the Nehari manifold
$\set{v \ne 0 : \dualp{\Phi'(v)}{v} = 0}$, by \eqref{Gmu}. Since
$\dualp{\Phi'(u_k)}{u_k} \to 0$ and $\pnorm{u_k} \to 0$ for the family
\eqref{bubble}, the least energy level is $0$ and is not attained. In particular
neither \cite[Theorem 2.12]{AroGiaHajVai-2025} nor Theorem \ref{thm:exist} extends
to $\mu = p^2/N$ by either method, and it is plausible that \eqref{P} has no
nontrivial solution there. For $p = 2$ and $\mu > 4/N$ this nonexistence holds for bounded weak solutions in strictly star-shaped domains by \cite[Corollary 1.4]{Sen} (see Remark \ref{rem:sen}), but the borderline value itself remains open.

\item {\em What does break the invariance.} By Remark \ref{rem:orbit} neither the
critical term nor the perturbation $\lambda\, h(u)$ breaks \eqref{orbit}, so the
borderline is doubly degenerate. A term that is not $p$-homogeneous up to a
logarithm does break it, for instance, $f(x,t) = h(t)\halfthin \ln^\gamma(e + |t|)$ with
$\gamma \in (0,1)$, which satisfies \ref{f1}--\ref{f3} and \ref{f5}, and for which
$\int_\Omega F(x,T_r u)\, dx \sim \frac{1}{p}\, \big(\frac{N}{p} \ln r\big)^\gamma
\pnorm{u}^p \to \infty$. Tracking this term through \eqref{level} and
\eqref{derivative-formula} shows that \eqref{bubble} remains a Palais-Smale
sequence at the level $0$ when $\gamma < 1 - 1/p$, and that the computation is
inconclusive for $\gamma \ge 1 - 1/p$. Whether compactness is restored there, on
some range of levels, seems to us the question worth pursuing at the borderline.
\end{enumroman}

\section{The geometry of \texorpdfstring{$\Phi$}{Phi} near the origin} \label{sec:geom}

\begin{proof}[Proof of Proposition \ref{thm:min}]
Fix $\eps > 0$ so small that
\[
\eps < \alpha, \qquad \theta_\eps := 1 - \frac{(\mu + \eps)\, N}{p^2} > 0, \qquad \eps < \frac{\theta_\eps}{4},
\]
which is possible since $0 < \alpha \le \mu < p^2/N$, and let $\rho_\eps > 0$ be as in Lemma \ref{lem:near-zero}. Taking $\rho_\eps$ smaller if necessary, we may assume that $C_e\, \rho_\eps \le \min \bgset{1,\vol{\Omega}^{1/p}}$. Let $u \in \X \setminus \set{0}$ with $\norm{u} \le \rho_\eps$. Then $0 < \pnorm{u} \le C_e \norm{u} \le \min \bgset{1,\vol{\Omega}^{1/p}}$. By Lemma \ref{lem:near-zero} and Lemma \ref{lem:log} $(b)$,
\begin{equation} \label{sub-crit}
p \int_\Omega F(x,u)\, dx \le \eps \left(\frac{N}{p^2}\, \E(u,u) - \pnorm{u}^p\halfthin \ln \pnorm{u} + \norm{u}^p\right) + (C_f + 1 + \eps k_2) \pnorm{u}^p
\end{equation}
(note that $|\!\ln \pnorm{u}\!| = - \ln \pnorm{u}$ since $\pnorm{u} \le 1$). By Lemma \ref{lem:Gbound},
\begin{equation} \label{crit}
p \int_\Omega \Gma(u)\, dx \le \frac{\mu N}{p^2}\, \E(u,u) + \alpha \pnorm{u}^p\halfthin \ln \pnorm{u} + k_3 \pnorm{u}^p.
\end{equation}
Subtracting \eqref{sub-crit} and \eqref{crit} from $\E(u,u)$ in \eqref{functional} and combining with \eqref{E-vs-norm} gives
\begin{equation} \label{min-key}
p\, \Phi(u) \ge \left(\frac{\theta_\eps}{2} - \eps\right) \norm{u}^p - (\alpha - \eps)\, \big(\ln \pnorm{u} + C\big) \pnorm{u}^p,
\end{equation}
where $C = (C_f + 1 + \eps k_2 + k_3 + \theta_\eps\halfthin C_\E)/(\alpha - \eps)$. Since $\pnorm{u} \le C_e \norm{u}$, we have $\ln \pnorm{u} + C \le 0$ if $\norm{u} \le e^{-C}/C_e$. Let $\rho = \min \set{\rho_\eps,e^{-C}/C_e}$. Since $\eps < \min \set{\alpha,\theta_\eps/4}$, \eqref{min-key} then gives \eqref{min} with $\beta = \theta_\eps/4p$.
\end{proof}

\begin{remark} \label{rem:beta}
In the model case $f(x,t) = \lambda\, h(t)$ (and, more generally, whenever $L_\eps$ may be taken to be $0$ in \eqref{growth-f}), the term $\eps \norm{u}^p$ is absent from Lemma \ref{lem:near-zero}, the constraint $\eps < \theta_\eps/4$ is not needed, and the proof gives $\beta = \theta_\eps/2p$ for every admissible $\eps > 0$, hence any
\[
\beta < \frac{1}{2p}\Big(1 - \frac{\mu N}{p^2}\Big).
\]
By Remark \ref{rem:sharp} $(ii)$, this is optimal.
\end{remark}

\section{Existence of a solution of positive energy} \label{sec:exist}

\begin{proof}[Proof of Theorem \ref{thm:exist}]
We apply the mountain pass theorem (see \cite{MR0370183}). We have $\Phi(0) = 0$,
\[
\norm{u} = \rho \implies \Phi(u) \ge \beta \rho^p
\]
by Proposition \ref{thm:min}, and there exists $u_1 \in \X$ with $\norm{u_1} > \rho$ such that $\Phi(u_1) \le 0$ by Lemma \ref{lem:infinity} $(ii)$. So $\Phi$ has the mountain pass geometry. Let $c \ge \beta \rho^p$ be the associated mountain pass level in \eqref{mp-level}. Since $\Phi$ satisfies the \PS{c} condition by Theorem \ref{thm:PS}, the mountain pass theorem gives a critical point $u$ of $\Phi$ with $\Phi(u) = c \ge \beta \rho^p > 0$, which is nontrivial since $\Phi(0) = 0$.
\end{proof}

\section{Multiplicity for odd \texorpdfstring{$f$}{f}} \label{sec:mult}

We will prove Theorem \ref{thm:mult} using the following abstract multiplicity result, which follows by combining the argument in the proof of \cite[Theorem 2.1]{MR4999814} with \cite[Proposition 3.42 $(ii)$]{MR2640827}.

\begin{theorem} \label{abs-mult}
Let $W$ be a Banach space and let $E \in C^1(W,\R)$ be an even functional with $E(0) = 0$ satisfying the {\em \PS{c}} condition for all $c > 0$. Assume that
\begin{equation} \label{abs-sphere}
\inf_{u \in S_\rho} E(u) > 0
\end{equation}
for some $\rho > 0$ and that for any $m \ge 1$, there exist a compact symmetric set $C \subset S_1$ with $i(C) \ge m$ and $R > \rho$ such that
\begin{equation} \label{abs-infinity}
\sup_{u \in C}\, E(Ru) \le 0.
\end{equation}
Then $E$ has a sequence of positive critical levels $c_j^\ast \nearrow + \infty$.
\end{theorem}

\begin{proof}[Proof of Theorem \ref{thm:mult}]
We apply Theorem \ref{abs-mult}. Clearly, $\Phi$ is an even $C^1$-functional on $\X$ with $\Phi(0) = 0$, and $\Phi$ satisfies the \PS{c} condition for all $c \in \R$ by Theorem \ref{thm:PS}. By Proposition \ref{thm:min},
\[
\inf_{u \in S_\rho}\, \Phi(u) \ge \beta \rho^p > 0.
\]
Let $m \ge 1$, let $Y$ be an $m$-dimensional subspace of $\X$, and let $C = S_1 \cap Y$. Then $C$ is a compact symmetric subset of $S_1$ with $i(C) = m$ by Proposition \ref{prop:index} $(i_8)$ applied in $Y$, and \eqref{abs-infinity} is immediate from Lemma \ref{lem:infinity} $(ii)$ for sufficiently large $R > \rho$. So $\Phi$ has a sequence of positive critical levels $c_j^\ast \nearrow + \infty$ by Theorem \ref{abs-mult}. Taking a pair $\pm u_j$ of critical points of $\Phi$ with $\Phi(u_j) = c_j^\ast$ gives a sequence of pairs of nontrivial weak solutions of problem \eqref{P} with $0 < \Phi(u_j) \nearrow + \infty$. Since $\Phi$ is bounded from above on bounded subsets of $\X$ by Lemma \ref{lem:infinity} $(iii)$, $\norm{u_j} \to \infty$.
\end{proof}

\begin{proof}[Proof of Corollary \ref{cor:model}]
Both $f \equiv 0$ and $f(x,t) = \lambda\, h(t)$ satisfy \ref{f1}, \ref{f2}, and \ref{f5} as noted in Section \ref{sec:problem}, and both are odd in $t$, so Theorem \ref{thm:mult} applies.
\end{proof}

\begin{remark} \label{fountain-thm}
Neither the spectrum of $L_{\Delta_p}$ nor any decomposition of $\X$ enters the proof of Theorem \ref{thm:mult}. The only topological input is $i(S_1 \cap Y) = \dim Y$. This is in contrast with the usual route to multiplicity for even functionals at positive levels, the fountain theorem of Bartsch (see \cite[Theorem 3.6]{MR1400007}), which requires a splitting $\X = \overline{\bigoplus_{j \ge 1} X_j}$ into finite dimensional subspaces together with a sequence of radii $\rho_k > 0$ such that
\[
\inf \set{\Phi(u) : u \in Z_k,\, \norm{u} = \rho_k} \to \infty, \qquad Z_k = \overline{\bigoplus_{j > k} X_j}.
\]
Two obstructions arise here. First, for $p \ne 2$ the operator $L_{\Delta_p}$ is not linear and there is no eigenspace decomposition of $\X$ of that form. Second, even for $p = 2$ the hypothesis on $Z_k$ is normally verified by showing that
\[
\sup\, \{\norm[\varphi]{u} : u \in Z_k,\, \norm{u} = 1\} \to 0,
\]
where $\norm[\varphi]{\cdot}$ is the norm of the space in which the nonlinearity is estimated. This fails outright in the present setting since that space is the critical Orlicz space $L^\varphi(\Omega)$ and the embedding $\X \hookrightarrow L^\varphi(\Omega)$ is not compact.
\end{remark}

\begin{remark} \label{rem:sphere-only}
Neither this section nor Section \ref{sec:exist} uses Proposition \ref{thm:min} in full. Both use it only through the inequality $\inf_{S_\rho} \Phi > 0$, which is hypothesis \eqref{abs-sphere} of Theorem \ref{abs-mult}. That is strictly weaker than the origin being a local minimizer of $\Phi$, and it survives perturbations for which the origin is a local {\em maximum} along every ray (a nonlinearity that is concave at the origin, say, multiplied by a sufficiently small coupling constant). For such a perturbation the conclusions of Theorems \ref{thm:exist} and \ref{thm:mult} persist unchanged, and in particular one still obtains an unbounded sequence of positive critical values $c_j^\ast \nearrow + \infty$. We note this since it is a consequence of the {\em global} compactness of Theorem \ref{thm:PS} that has no counterpart in the classical theory of critical concave-convex problems, where the Palais-Smale condition is available only below a threshold and the positive levels are correspondingly limited in number.
\end{remark}

\section{The spectral case \texorpdfstring{$\alpha = 0$}{alpha = 0}: critical groups at the origin} \label{sec:origin}

Throughout this section and Section \ref{sec:exist0} we take $\alpha = 0$, so that
\[
\gma(u) = \mu\, h(u)\halfthin \lplus |u|
\]
and
\[
\Gma(u) = \mu\halfthin G^+(u) = \frac{\mu}{p} \left[|u|^p \lplus |u| - \frac{1}{p}\, (|u|^p - 1)^+\right]
\]
by \eqref{Gpieces} and \eqref{Gsplit}. In particular, $\gma$ and $\Gma$ vanish identically on $[-1,1]$. We study problem \eqref{Plam} of the introduction with $\lambda \in \R$ and $f$ satisfying \ref{f1}--\ref{f4}. By Theorem \ref{thm:PS}, the associated functional $\Phi_\lambda$ in \eqref{functional-lam} satisfies the Palais-Smale condition at every level. The vanishing of $G^+$ on $[-1,1]$ makes the deformation below remove the critical term altogether, and is decisive.

\subsection{The deformation}

Fix $\chi \in C^\infty([0,\infty),[0,1])$ with $\chi \equiv 0$ on $[0,1/2]$ and $\chi \equiv 1$ on $[1,\infty)$. For $\delta \in (0,1)$ and $\tau \in [0,1]$, let
\begin{equation} \label{sigma}
\vartheta(t) = \chi(|t|/\delta), \qquad \sigma_\tau(t) = (1 - \tau\, \vartheta(t))\, t
\end{equation}
and set
\begin{equation} \label{Phit}
\Phi_\tau(u) = \frac{1}{p}\, \E(u,u) - \frac{\lambda}{p} \pnorm{u}^p - \int_\Omega F(x,\sigma_\tau(u))\, dx - \mu \int_\Omega G^+(\sigma_\tau(u))\, dx,
\end{equation}
so that $\Phi_0 = \Phi_\lambda$.

\begin{lemma} \label{lem:deform}
Let $\delta \in (0,1)$, $\tau \in [0,1]$, and $t \in \R$. Then
\begin{enumroman}
\item $\sigma_\tau(t) = t,\, \sigma_\tau'(t) = 1$ for $|t| \le \delta/2$ and $|\sigma_\tau(t)| \le |t|,\, |\sigma_\tau'(t)| \le 1 + \norm[\infty]{\chi'}$ for all $t$,
\item $\sigma_1(t) = 0$ for $|t| \ge \delta$ and $|\sigma_1(t)| \le \delta$ for all $t$, and in particular,
    \[
    G^+(\sigma_1(t)) \equiv 0, \qquad |F(x,\sigma_1(t))| \le \eta_\delta\halfthin |t|^p,
    \]
    where $\eta_\delta$ is as in \eqref{G-small},
\item writing
    \begin{align*}
    f_\tau(x,t) & = \partial_t\, [F(x,\sigma_\tau(t)) + \mu\halfthin G^+(\sigma_\tau(t))]\\[5pt]
    & = [f(x,\sigma_\tau(t)) + \mu\, h(\sigma_\tau(t))\halfthin \lplus |\sigma_\tau(t)|]\, \sigma_\tau'(t),
    \end{align*}
    for any $\eps > 0$, there exists $C_\eps > 0$, depending only on $\eps$, $\chi$, and $f$, such that
    \begin{equation} \label{Gt-bound}
    |f_\tau(x,t)| \le C_\eps\, |t|^{p-1} + (\mu + \eps)\, |t|^{p-1} \lplus |t|.
    \end{equation}
\end{enumroman}
\end{lemma}

\begin{proof}
$(i)$ This follows from $0 \le \vartheta \le 1$, $|\vartheta'(t)\, t| = |\chi'(|t|/\delta)|\, |t|/\delta \le \norm[\infty]{\chi'}$, and $\vartheta \equiv 0 \equiv \vartheta'$ on $\set{|t| \le \delta/2}$.

$(ii)$ For $|t| \ge \delta$, $\vartheta(t) = 1$ and $\sigma_1(t) = 0$. For $|t| < \delta$, $|\sigma_1(t)| \le |t| < \delta$. Since $\delta < 1$ and $G^+ \equiv 0$ on $[-1,1]$, the first assertion follows. The second is \eqref{G-small} together with $|\sigma_1(t)| \le |t|$.

$(iii)$ If $|t| \le \delta$, then $|\sigma_\tau(t)| \le \delta < 1$ and hence $h(\sigma_\tau(t))\halfthin \lplus |\sigma_\tau(t)| = 0$. If $|t| > \delta$, then $\vartheta(t) = 1$ and hence $\sigma_\tau(t) = (1 - \tau)\, t$ and $\sigma_\tau'(t) = 1 - \tau$, so
\[
|h(\sigma_\tau(t))|\halfthin \lplus |\sigma_\tau(t)|\, |\sigma_\tau'(t)| = (1 - \tau)^p\, |t|^{p-1} \lplus ((1 - \tau)\, |t|) \le |t|^{p-1} \lplus |t|.
\]
For the subcritical part, we set $\kappa = 1 + \norm[\infty]{\chi'}$ and apply \eqref{growth0} with $\eps/\kappa$ in place of $\eps$. Since $|\sigma_\tau(t)| \le |t|$ and $s \mapsto s^{p-1} \lplus s$ is nondecreasing for $s > 0$,
\[
|f(x,\sigma_\tau(t))| \le B_{\eps/\kappa}\, |t|^{p-1} + \frac{\eps}{\kappa}\, |t|^{p-1} \lplus |t|,
\]
and multiplying by $|\sigma_\tau'(t)| \le \kappa$ from $(i)$ gives \eqref{Gt-bound} with $C_\eps = \kappa\halfthin B_{\eps/\kappa}$.
\end{proof}

Part $(iii)$ is the crucial uniformity. {\em Along the deformation the coefficient of the critical term can be taken as close to $\mu$ as we please}, the deformation inflating only the subcritical coefficient, and nothing depends on $\delta$. This has the following consequences.

\begin{lemma} \label{lem:PS-t}
For each $\tau \in [0,1]$, $\Phi_\tau$ belongs to $C^1(\X,\R)$ and satisfies $\Phi_\tau(0) = 0$. For any $\rho > 0$, each $\Phi_\tau$ satisfies the Palais-Smale condition on $B_\rho$ and the mapping $[0,1] \to C^1(B_\rho),\, \tau \mapsto \Phi_\tau$ is continuous.
\end{lemma}

\begin{proof}
Fix $\eps > 0$ with $\mu + \eps < p^2/N$. By Lemma \ref{lem:deform} $(iii)$, the nonlinearity of $\Phi_\tau$ satisfies the growth condition of the critical problem, with critical coefficient $\mu + \eps < p^2/N$ and subcritical coefficient $|\lambda| + C_\eps$, and the boundedness of Palais-Smale sequences is automatic in $B_\rho$, so the proofs of \cite[Lemma 4.3]{AroGiaHajVai-2025} and Theorem \ref{thm:PS} apply verbatim. Continuity in $\tau$ follows from $|\sigma_{\tau_1}(t) - \sigma_{\tau_2}(t)| \le |\tau_1 - \tau_2|\, |t|$, Lemma \ref{lem:deform} $(iii)$, and Lemma \ref{lem:conv}.
\end{proof}

\begin{lemma} \label{lem:nocrit}
For any $\delta \in (0,1)$, there exists $\rho_0 = \rho_0(\delta) > 0$ such that if $u \in \overline{B}_{\rho_0} \setminus \set{0}$ and $\Phi_\tau'(u) = 0$ for some $\tau \in [0,1]$, then $\Phi_\lambda'(u) = 0$.
\end{lemma}

\begin{proof}
Fix $\eps > 0$ with $\mu + \eps < p^2/N$. Let $u \in \X$ be a critical point of $\Phi_\tau$. By Lemma \ref{lem:deform} $(iii)$, for all $v \in \X$ with $v \ge 0$,
\[
\E(u,v) = \int_\Omega [\lambda\, h(u) + f_\tau(x,u)]\, v\, dx \le \int_\Omega \left[B\, |u|^{p-1} + (\mu + \eps)\, |u|^{p-1} \lplus |u|\right] v\, dx
\]
with $B = |\lambda| + C_\eps$ independent of $\tau$ and $\delta$, and the same holds with $u$ replaced by $-u$. So Theorem \ref{thm:Linfty} gives
\[
\norm[L^\infty(\Omega)]{u} \le C \max \bgset{\mathcal N_u,\mathcal N_u^{1/\theta}}
\]
with $\theta = 1 - (\mu + \eps)\, N/p^2 \in (0,1)$ and $C > 0$ depending only on $N$, $p$, $\mu + \eps$, $B$, and $\Omega$. By H\"{o}lder's inequality and $\pnorm{u} \le C_e \norm{u}$, the right-hand side tends to $0$ as $\norm{u} \to 0$, uniformly in $\tau \in [0,1]$ and $\delta \in (0,1)$. Choose $\rho_0 > 0$ so small that it is $\le \delta/2$ for $\norm{u} \le \rho_0$. Then $|u| \le \delta/2$ a.e.\! and hence $f_\tau(x,u) = f(x,u) + \mu\, h(u)\halfthin \lplus |u|$ a.e.\! by Lemma \ref{lem:deform} $(i)$, so $\Phi_\lambda'(u) = \Phi_\tau'(u) = 0$.
\end{proof}

\subsection{The local analysis of \texorpdfstring{$\Phi_1$}{Phi\_1}}

By Lemma \ref{lem:deform} $(ii)$,
\begin{equation} \label{Phi1}
\Phi_1(u) = \frac{1}{p}\, \E(u,u) - \frac{\lambda}{p} \pnorm{u}^p + R(u),
\end{equation}
where $R(u) = - \int_\Omega F(x,\sigma_1(u))\, dx$ satisfies
\begin{equation} \label{R}
|R(u)| \le \eta_\delta \pnorm{u}^p \quad \forall u \in \X,
\end{equation}
{\em with no critical term at all}. The analysis of $\Phi_1$ near the origin is therefore the same as for the eigenvalue problem.

\begin{lemma} \label{lem:Phi1}
Let $\delta \in (0,1)$.
\begin{enumroman}
\item If $\lambda < \lambda_1$ and
    \begin{equation} \label{eta-small-1}
    p\halfthin \eta_\delta < \lambda_1 - \lambda,
    \end{equation}
    then $\Phi_1 > 0$ on $\X \setminus \set{0}$ and hence $C^q(\Phi_1,0) \isom \delta_{q0}\, \Z_2$ for all $q \ge 0$.
\item If $\lambda_k < \lambda < \lambda_{k+1}$ for some $k \ge 1$ and
    \begin{equation} \label{eta-small-2}
    p\halfthin \eta_\delta < \min \set{\lambda - \lambda_k,\lambda_{k+1} - \lambda},
    \end{equation}
    then $\Phi_1$ has a cohomological local splitting near the origin in dimension $k$ and hence $C^k(\Phi_1,0) \ne 0$.
\end{enumroman}
\end{lemma}

\begin{proof}
$(i)$ By \eqref{Phi1}, \eqref{lambda1}, \eqref{R}, and \eqref{eta-small-1},
\[
\Phi_1(u) \ge \frac{1}{p}\, (\lambda_1 - \lambda - p\halfthin \eta_\delta) \pnorm{u}^p > 0 \quad \forall u \in \X \setminus \set{0}.
\]
So $\Phi_1^0 = \set{0}$ and hence $C^q(\Phi_1,0) = H^q(\set{0},\emptyset) \isom \delta_{q0}\, \Z_2$.

$(ii)$ Let $\rho > 0$ and let
\[
A_0 = \bgset{u \in S_\rho : \tI(u) \le \lambda_k}, \qquad B_0 = \bgset{u \in S_\rho : \tI(u) \ge \lambda_{k+1}},
\]
which are disjoint closed symmetric subsets of $S_\rho$ since $\tI$ is continuous and even. By Lemma \ref{lem:transport}, applied with $a = \lambda_k$ and $a = \lambda_{k+1}$ in turn, and \eqref{index-chain},
\begin{equation} \label{splitting-index}
i(A_0) = i(\I^{\lambda_k}) = k = i(\M_p \setminus \I_{\lambda_{k+1}}) = i(S_\rho \setminus B_0),
\end{equation}
which is \eqref{split-index}. Since
\[
\Phi_1(u) = \frac{1}{p}\, \big(\tI(u) - \lambda\big) \pnorm{u}^p + R(u)
\]
(see \eqref{rayleigh}) and $\tI$ is $0$-homogeneous,
\[
\Phi_1(tu) \le \frac{t^p}{p}\, (\lambda_k - \lambda + p\halfthin \eta_\delta) \pnorm{u}^p \le 0 \quad \forall u \in A_0,\, 0 \le t \le 1
\]
and
\[
\Phi_1(tu) \ge \frac{t^p}{p}\, (\lambda_{k+1} - \lambda - p\halfthin \eta_\delta) \pnorm{u}^p > 0 \quad \forall u \in B_0,\, 0 < t \le 1
\]
by \eqref{R} and \eqref{eta-small-2}. This is \eqref{split-sign}. So $\Phi_1$ has a cohomological local splitting near the origin in dimension $k$ and hence $C^k(\Phi_1,0) \ne 0$ by Proposition \ref{prop:PAO334}.
\end{proof}

\subsection{Proof of Theorem \ref{thm:origin}}

\begin{proof}[Proof of Theorem \ref{thm:origin}]
Fix $\eps > 0$ with $\mu + \eps < p^2/N$. By \eqref{G-small}, there exists $\delta \in (0,1)$ such that \eqref{eta-small-1} holds in case $(i)$ and \eqref{eta-small-2} holds in case $(ii)$. Let $\rho_0 = \rho_0(\delta) > 0$ be as in Lemma \ref{lem:nocrit}. Since the origin is an isolated critical point of $\Phi_\lambda$, taking $\rho_0$ smaller if necessary, we may assume that $\Phi_\lambda$ has no critical point in $\overline{B}_{\rho_0} \setminus \set{0}$. By Lemma \ref{lem:nocrit}, the same is then true of all $\Phi_\tau,\, \tau \in [0,1]$. By Lemma \ref{lem:PS-t}, each $\Phi_\tau \in C^1(\X,\R)$ satisfies $\Phi_\tau(0) = 0$ and the Palais-Smale condition on $B_{\rho_0}$, and the mapping $[0,1] \to C^1(B_{\rho_0}),\, \tau \mapsto \Phi_\tau$ is continuous. So Proposition \ref{prop:homotopy} applies and gives
\[
C^q(\Phi_\lambda,0) = C^q(\Phi_0,0) \isom C^q(\Phi_1,0) \qquad \forall q \ge 0.
\]
In case $(i)$, Lemma \ref{lem:Phi1} $(i)$ gives $C^q(\Phi_1,0) \isom \delta_{q0}\, \Z_2$. In case $(ii)$, Lemma \ref{lem:Phi1} $(ii)$ gives $C^k(\Phi_1,0) \ne 0$.
\end{proof}

\begin{remark} \label{rem:gap}
Had we worked with $\Phi_\lambda$ directly, the term $\mu p \int_\Omega G^+(u)\, dx$ would have had to be estimated by \eqref{Gbound} with $\alpha = 0$, which charges it against $\E(u,u)$ at the critical rate $N/p^2$. On a cone $\bgset{\tI \ge a}$ with $a < \lambda_{k+1}$, this costs a factor $\theta$ and, after optimizing over the admissible $a$, leaves only
\[
\lambda < \theta\halfthin \lambda_{k+1} + (1 - \theta)\, \lambda_1 = \lambda^\mu_{k+1}
\]
with $\lambda^\mu_{k+1}$ as in \eqref{shifted}. By \eqref{not-little-o}, this loss is not an artifact of the constants. The critical term is genuinely not $\o(\norm{u}^p)$ as $\norm{u} \to 0$, so no refinement of the estimate can remove it. What the deformation does is replace the estimate by an identity. Indeed, $\Phi_1$ simply has no critical term, so the only error is $\eta_\delta \pnorm{u}^p$, which {\em can} be made as small as we please by shrinking $\delta$. The price is Lemma \ref{lem:nocrit}, and hence Theorem \ref{thm:Linfty}.
\end{remark}

\begin{remark}
The device of \cite[Lemma 3.3]{MR2661274} is used there to convert a {\em local} sign condition on $F$ into a global one, so that $\delta$ is prescribed in advance by that sign condition and the regularity input is needed in the strong form $\norm[\infty]{u_j} \to 0$ for sequences of solutions of the perturbed problems. Here no sign condition is imposed, $\delta$ is at our disposal, and the perturbation is used instead to delete the critical term, which is possible precisely since $G^+$ vanishes on $[-1,1]$.
\end{remark}

\section{A nontrivial solution in the spectral case} \label{sec:exist0}

\begin{lemma} \label{lem:sublevel}
Let $a_0$ be as in Lemma \ref{lem:H}. Then for any $a < a_0$, $\Phi_\lambda^a$ is a deformation retract of $\X \setminus \set{0}$. In particular, $\Phi_\lambda^a$ is nonempty and contractible, and
\begin{equation} \label{trivial-pair}
H^q\big(\X,\Phi_\lambda^a\big) = 0 \qquad \forall q \ge 0.
\end{equation}
\end{lemma}

\begin{proof}
For $u \in S_1$, $\Phi_\lambda(tu) \le a$ for all sufficiently large $t > 0$ by Lemma \ref{lem:infinity} $(ii)$, and
\[
\Phi_\lambda(tu) \le a \implies \frac{d}{dt}\, \Phi_\lambda(tu) = \frac{p}{t}\, [\Phi_\lambda(tu) - \mathcal H(tu)] \le \frac{p}{t}\, (a - a_0) < 0
\]
by \eqref{H-identity}. So there is a unique $T_a(u) > 0$ such that
\[
t < (\text{resp.} =,\, >)\: T_a(u) \implies \Phi_\lambda(tu) > (\text{resp.} =,\, <)\: a
\]
and the map $T_a : S_1 \to (0,\infty)$ is $C^1$ by the implicit function theorem. Then
\[
(\X \setminus \set{0}) \times [0,1] \to \X \setminus \set{0}, \quad (u,s) \mapsto
\begin{cases}
(1 - s)\, u + s\, T_a(\widetilde{u})\, \widetilde{u}, & u \notin \Phi_\lambda^a\\[5pt]
u, & u \in \Phi_\lambda^a,
\end{cases}
\]
where $\widetilde{u} = u/\norm{u}$, is a deformation retraction of $\X \setminus \set{0}$ onto $\Phi_\lambda^a$. On the other hand, $\X \setminus \set{0}$ is homotopy equivalent to $S_1$, which is contractible since $\X$ is an infinite dimensional normed space, so $\Phi_\lambda^a$ is contractible. So $\widetilde H^q(\X) = \widetilde H^q(\Phi_\lambda^a) = 0$ for all $q$, and the long exact sequence of the pair $(\X,\Phi_\lambda^a)$ gives \eqref{trivial-pair}.
\end{proof}

In the terminology of \cite{MR1420790} (see also \cite[Section 3.5]{MR2640827}), \eqref{trivial-pair} says that all critical groups of $\Phi_\lambda$ at infinity are trivial.

\begin{proof}[Proof of Theorem \ref{thm:exist0}]
Suppose, to the contrary, that the origin is the only critical point of $\Phi_\lambda$. Then it is isolated and hence there is a $q \ge 0$ such that
\begin{equation} \label{nontrivial-group}
C^q(\Phi_\lambda,0) \ne 0
\end{equation}
by Theorem \ref{thm:origin}, namely, $q = 0$ in case $(i)$ and $q = k \ge 1$ in case $(ii)$. Fix an $a < a_0 \le 0$. Then $0$ is the only critical value of $\Phi_\lambda$ in $[a,+\infty)$ and the origin is the only critical point of $\Phi_\lambda$ at that level. Since $\Phi_\lambda$ satisfies the \PS{c} condition for all $c \in \R$ by Theorem \ref{thm:PS}, it follows that
\[
H^q\big(\X,\Phi_\lambda^a\big) \isom C^q(\Phi_\lambda,0) \qquad \forall q \ge 0
\]
(see, e.g., \cite[Proposition 3.12]{MR2640827}), contradicting \eqref{trivial-pair} and \eqref{nontrivial-group}. Hence $\Phi_\lambda$ has a critical point $u \ne 0$, i.e., problem \eqref{Plam} has a nontrivial weak solution, and $\Phi_\lambda(u) \ge a_0$ by \eqref{H-identity}.
\end{proof}

\begin{proof}[Proof of Corollary \ref{cor:model0}]
The function $f \equiv 0$ satisfies \ref{f1}--\ref{f4}, with $\delta = c_0 = 0$ in \ref{f3}. Since $\lambda_k \nearrow \infty$, every $\lambda \in \R$ that is not one of the $\lambda_k$ satisfies either $\lambda < \lambda_1$ or $\lambda_k < \lambda < \lambda_{k+1}$ for some $k \ge 1$. So the conclusion follows from Theorem \ref{thm:exist0}.
\end{proof}

\begin{remark} \label{nontriv-crit-grp}
Theorem \ref{thm:exist0} actually produces a critical point with a nontrivial critical group (see \cite[Theorem 2.1]{MR1749421}), so it also yields Morse theoretic information about the solution. We also note that Theorem \ref{thm:PS} makes the standard mountain pass and linking theorems directly applicable to \eqref{Plam}, with no recourse to arguments that avoid the Palais-Smale condition.
\end{remark}

\begin{remark}
Theorem \ref{thm:Linfty} applies in particular to weak solutions of \eqref{Plam}. The maximum and comparison principles of \cite[Theorems 1.7 and 1.8]{MR5039463}, whose hypotheses include boundedness of one of the functions compared, are therefore available for \eqref{Plam}.
\end{remark}

\def\cprime{$''$}

\appendix

\section{An \texorpdfstring{$L^\infty$}{L\textasciicircum\textinfty} bound} \label{sec:Linfty}

Throughout this section $u \in \X$ satisfies \eqref{A} with $0 < \mu < p^2/N$ and $B \ge 0$. All
the test functions used are supported in $\set{u > \sigma}$ with $\sigma \ge e$, so we write $u$
for $u^+$ wherever convenient.

\subsection{Logarithmic integrability}

The engine of this subsection is the following convexity inequality, which turns a monotone test function into a seminorm.

\begin{lemma} \label{lem:jensen}
Let $\Psi : \R \to \R$ be nondecreasing and locally Lipschitz with $\Psi(0) = 0$, and set
$\Psi_1(t) = \int_0^t \big(\Psi'(s)\big)^{1/p}\, ds$. Then
\[
h(a-b)\, \big(\Psi(a) - \Psi(b)\big) \ \ge\ \abs{\Psi_1(a) - \Psi_1(b)}^p \qquad \forall a, b \in \R.
\]
\end{lemma}

\begin{proof}
We may assume $a > b$. By H\"{o}lder's inequality,
\[
\abs{\Psi_1(a) - \Psi_1(b)}^p = \Big(\int_b^a (\Psi')^{1/p}\Big)^p
\le (a-b)^{p-1} \int_b^a \Psi' = h(a-b) \big(\Psi(a) - \Psi(b)\big).
\]
\end{proof}

Fix $\sigma \ge e$, $\beta \ge 1$, and $n \in \N$, write
$L(s) = \ln\halfthin (s/\sigma)$ for $s \ge \sigma$ and $L_n = \min \set{L,\ln n}$, and put
\begin{equation} \label{test-fn}
\Psi(s) = \int_\sigma^{s^+} L_n(r)^\beta\, dr, \qquad
\Psi_1(s) = \int_\sigma^{s^+} L_n(r)^{\beta/p}\, dr,
\end{equation}
both understood to vanish for $s \le \sigma$. Then $\Psi$ is nondecreasing, $C^1$, and globally
Lipschitz with constant $(\ln n)^\beta$, so $\Psi(u) \in \X$ for $u \in \X$, and likewise
$\Psi_1(u) \in \X$. Moreover, $\Psi_1' = (\Psi')^{1/p}$, so $\Psi_1$ is the function of Lemma
\ref{lem:jensen}. {\em It is essential that the truncation act on the logarithm rather than on
$\Psi$ itself}, since truncating $\Psi$ would destroy the comparison \eqref{asymptotics2} on
$\set{u > \sigma n}$ and with it the sharp absorption.

Substituting $r = \sigma e^y$ and integrating by parts gives
\[
\int_\sigma^{\sigma e^L} \ln^a(r/\sigma)\, dr = \sigma e^L L^a \big(1 + \O(1/L)\big),
\]
so for every $\eps \in (0,1)$ there is an $L_\eps = L_\eps(\beta,p)$, independent of $n$ and $\sigma$, with
\begin{equation} \label{asymptotics}
\Psi(s) \le (1+\eps)\, s\, L(s)^\beta, \qquad \Psi_1(s) \ge (1-\eps)\, s\, L(s)^{\beta/p}
\qquad \text{for } L_\eps \le L(s) \le \ln n.
\end{equation}
For $L(s) > \ln n$, writing $s_n = \sigma n$ we have
$\Psi(s) = \Psi(s_n) + (\ln n)^\beta (s - s_n)$ and
$\Psi_1(s) = \Psi_1(s_n) + (\ln n)^{\beta/p} (s - s_n)$, so \eqref{asymptotics} at $s = s_n$
gives $\Psi(s) \le (1+\eps)\, s\, (\ln n)^\beta$ and
$\Psi_1(s) \ge (1-\eps)\, s\, (\ln n)^{\beta/p}$. Hence, for all $s$ with $L(s) \ge L_\eps$ and
all $n \ge e^{L_\eps}$,
\begin{equation} \label{asymptotics2}
\Psi(s) \le (1+\eps)\, s\, L_n(s)^\beta, \qquad \Psi_1(s) \ge (1-\eps)\, s\, L_n(s)^{\beta/p},
\end{equation}
{\em uniformly in $n$}. We also record the $n$-independent bound
$\Psi_1(s) \le (1+\eps)\, s\, L(s)^{\beta/p}$ for $L(s) \ge L_\eps$.

\begin{proof}[Proof of Theorem \ref{thm:Linfty} $(i)$]
It suffices to treat integer $m$, and we argue by induction. The case $m = 0$ is trivial and the
step from $m = 0$ to $m = 1$ is the case $\beta = 1$ below with $I_0$ replaced by
$\pnorm{u}^p$. Assume
\begin{equation} \label{induction}
I_\beta := \int_\Omega \big(u^+\big)^p \big(\lplus u^+\big)^\beta\, dx < \infty
\end{equation}
for some $\beta \ge 1$. We show that $I_{\beta+1} < \infty$. Let $\Psi$, $\Psi_1$ be as in
\eqref{test-fn}, with $\sigma \ge e$ to be fixed and $n \ge e^{L_\eps}$ arbitrary, and put
$v = \Psi(u) \ge 0$, $w = \Psi_1(u)$, both in $\X$. All the estimates below are uniform in $n$,
and we let $n \to \infty$ at the end by monotone convergence.

{\em Step 1. The test.} By Lemma \ref{lem:jensen} applied pointwise with $a = u(x)$, $b = u(y)$,
\begin{equation} \label{A-step1}
[w]_k^p \le [u,v]_k = \E(u,v) - \mathcal F(u,v) - \rho_N(p) \int_\Omega h(u)\, v\, dx.
\end{equation}
By \eqref{A} and $\lplus|u| = \ln u$ on $\set{u > \sigma} \supseteq \set{v > 0}$,
\begin{equation} \label{A-step2}
\E(u,v) \le \int_{\set{u > \sigma}} \big(B + \mu \ln u\big)\, u^{p-1}\, \Psi(u)\, dx.
\end{equation}
For $\mathcal F$ we use \eqref{Fkernel}, \eqref{elementary}, $j \le C_{N,\halfthin p}$ on $\set{|z| \ge 1}$ and $u = 0$
outside $\Omega$, together with $1 \le u^{p-1}/\sigma^{p-1}$ and, for $p > 2$,
$|u|^{p-2} \le u^{p-1}/\sigma$ on $\set{u > \sigma}$ to obtain
\begin{multline} \label{A-step3}
- \mathcal F(u,v) \le C_{N,\halfthin p} \int_\Omega \Big(c_p \pnorm[p-1]{u}^{p-1}
+ \mathbf 1_{\set{p>2}} (p-1) \pnorm[1]{u}\, |u(x)|^{p-2}\Big) v(x)\, dx\\[5pt]
\le c_1 \int_{\set{u > \sigma}} u^{p-1} \Psi(u)\, dx,
\end{multline}
with $c_1$ independent of $n$. The same bound controls $- \rho_N(p) \int h(u) v$. Hence
\begin{equation} \label{A-step4}
[w]_k^p \le \mu \int_{\set{u > \sigma}} u^{p-1} \Psi(u)\halfthin \ln u\, dx
+ c_2 \int_{\set{u > \sigma}} u^{p-1} \Psi(u)\, dx.
\end{equation}

{\em Step 2. The logarithmic Sobolev inequality.} By \eqref{Esplit},
$\abs{\mathcal F(w,w)} \le C \pnorm{w}^p$, and \eqref{logsob},
\begin{equation} \label{A-step5}
[w]_k^p = \E(w,w) - \mathcal F(w,w) - \rho_N(p) \pnorm{w}^p
\ \ge\ \frac{p^2}{N} \int_\Omega w^p \ln w\, dx - \frac{p^2}{N} \pnorm{w}^p \ln \pnorm{w}
- c_3 \pnorm{w}^p.
\end{equation}

{\em Step 3. Absorption.} Fix $\eps \in (0,1)$ with
\begin{equation} \label{eps-choice}
(1-\eps)^p\, \frac{p^2}{N} \ > \ (1+\eps)\, \mu,
\end{equation}
which is possible since $\mu < p^2/N$, and let $L_\eps$ be as in \eqref{asymptotics2},
enlarged so that $\frac{\beta}{p} \ln L_\eps + \ln(1-\eps) \ge 0$. Split $\set{u > \sigma}$ into
$\Omega_1 = \set{\sigma < u \le \sigma e^{L_\eps}}$ and
$\Omega_2 = \set{u > \sigma e^{L_\eps}}$.

On $\Omega_1$ we have $L_n \le L \le L_\eps$, so $\Psi(u) \le L_\eps^\beta u$ and
$w \le L_\eps^{\beta/p} u$. All the integrands in \eqref{A-step4} and \eqref{A-step5} are then
bounded by constants times $u^p$, and their contribution is at most $c\, \pnorm{u}^p$.

On $\Omega_2$ we use \eqref{asymptotics2}. First, $w \ge (1-\eps) u L_n^{\beta/p}$ gives
$\ln w \ge \ln u + \frac{\beta}{p} \ln L_n + \ln(1-\eps) \ge \ln u > 0$, so
$w^p \ln w \ge (1-\eps)^p u^p L_n^\beta \ln u$ there, while $w^p \ln w \ge - 1/ep$ everywhere.
Second, $u^{p-1} \Psi(u)\halfthin \ln u \le (1+\eps)\, u^p L_n^\beta \ln u$ and
$u^{p-1} \Psi(u) \le (1+\eps)\, u^p L_n^\beta$ on $\Omega_2$. Inserting these into
\eqref{A-step4} and \eqref{A-step5},
\begin{multline*}
\Big[(1-\eps)^p\, \frac{p^2}{N} - (1+\eps) \mu\Big]
\int_{\Omega_2} u^p L_n^\beta \ln u\, dx\\[5pt]
\le\ c_4 \int_\Omega u^p L^\beta\, dx + \frac{p^2}{N} \pnorm{w}^p \ln \pnorm{w}
+ c_5 \pnorm{w}^p + c_6,
\end{multline*}
with $c_4,\dotsc,c_6$ independent of $n$. By the $n$-independent bound following
\eqref{asymptotics2},
$\pnorm{w}^p \le (1+\eps)^p I_\beta + c_7 \pnorm{u}^p \le c_8 (1 + I_\beta)$, again uniformly in
$n$, and $\int_\Omega u^p L^\beta \le I_\beta$. Since $\ln u \ge L \ge L_n$ on
$\set{u > \sigma}$,
\[
\int_{\Omega_2} u^p L_n^{\beta+1}\, dx \ \le\ \int_{\Omega_2} u^p L_n^\beta \ln u\, dx
\ \le\ c_9 \big(1 + I_\beta + I_\beta \ln\halfthin (1 + I_\beta)\big),
\]
with $c_9$ independent of $n$. Letting $n \to \infty$, so that $L_n \uparrow L$, monotone
convergence gives $\int_{\Omega_2} u^p L^{\beta+1}\, dx < \infty$. Adding the contributions of
$\Omega_1$ and of $\set{u \le \sigma}$, which are bounded by
$(\ln \sigma + L_\eps)^{\beta+1} \pnorm{u}^p$, we obtain $I_{\beta+1} < \infty$.
\end{proof}

\begin{remark}
The sharp constant $N/p^2$ in \eqref{logsob} enters only through \eqref{eps-choice}, i.e., the
hypothesis $\mu < p^2/N$ is used exactly once, to make the absorption possible.
\end{remark}

\subsection{The level-set inequality}

\begin{lemma} \label{lem:level}
Let $u \in \X$ and let $c \ge 0$ be measurable on $\Omega$ with
\begin{equation} \label{Ac}
\E(u,v) \le \int_\Omega c(x)\, |u|^{p-1}\, v\, dx \qquad \forall\, v \in \X,\ v \ge 0.
\end{equation}
Then for every $t > 0$ and every $\delta \in (0,1)$,
\begin{multline} \label{levelA}
\int_{\set{u > t}} \Big[\Lambda(\delta) + \rho_N(p) - c(x)\Big]\, u^{p-1}\, (u-t)\, dx\\[5pt]
\le\ \mathcal K(\delta) \int_{\set{u > t}} (u-t)\, dx
+ \mathcal K'(\delta) \int_{\set{u > t}} u^{p-2} (u-t)\, dx,
\end{multline}
where
\[
\mathcal K(\delta) = c_p \Big(\pnorm{u}^{p-1} \norm[L^p(\R^N)]{q_\delta}
+ C_{N,\halfthin p} \pnorm[p-1]{u}^{p-1}\Big),
\]
\[
\mathcal K'(\delta) = \mathbf 1_{\set{p>2}}\, (p-1)\Big(\pnorm{u} \norm[L^{p'}\!(\R^N)]{q_\delta}
+ C_{N,\halfthin p} \pnorm[1]{u}\Big).
\]
\end{lemma}

\begin{proof}
Let $v = (u-t)^+ \in \X$. Since $v$ is a nondecreasing function of $u$, we have
$h(u(x)-u(y))(v(x)-v(y)) \ge 0$ pointwise, so $[u,v]_{k_\delta} \ge 0$. Hence
\eqref{master-split} and \eqref{Ac} give
\[
\big(\Lambda(\delta) + \rho_N(p)\big) \int_\Omega h(u)\, v\, dx
\le \int_\Omega c(x)\, u^{p-1}\, v\, dx - \mathcal R_\delta(u,v) - \mathcal F(u,v),
\]
where we used that $u > t > 0$ on $\set{v > 0}$, so $h(u) v = |u|^{p-1} v = u^{p-1} v$ there. By
\eqref{split-delta}, \eqref{elementary}, and H\"{o}lder's inequality,
\begin{multline*}
- \mathcal R_\delta(u,v) \le \int_\Omega v(x) \int_{\R^N} \mathcal D_p\big(u(x),u(y)\big)\, q_\delta(x-y)\, dydx\\[5pt]
\le \int_\Omega v \Big(c_p \pnorm{u}^{p-1} \norm[L^p]{q_\delta}
+ \mathbf 1_{\set{p>2}} (p-1) \pnorm{u} \norm[L^{p'}]{q_\delta}\, u^{p-2}\Big) dx,
\end{multline*}
and the same computation with $q_\delta$ replaced by $j$, using $j \le C_{N,\halfthin p}$ on
$\set{|z| \ge 1}$ and $u = 0$ outside $\Omega$, gives
\[
- \mathcal F(u,v) \le \int_\Omega v \Big(c_p C_{N,\halfthin p} \pnorm[p-1]{u}^{p-1}
+ \mathbf 1_{\set{p>2}} (p-1) C_{N,\halfthin p} \pnorm[1]{u}\, u^{p-2}\Big) dx. \qedhere
\]
\end{proof}

Under \eqref{A} we may apply Lemma \ref{lem:level} with $c(x) = B + \mu \lplus|u(x)|$, and then
$c(x) = B + \mu \ln u(x)$ on $\set{u > t}$ once $t \ge 1$. Given $t \ge e$ and $\Lambda_1 > 0$,
choose $\delta = \delta(t,\Lambda_1) \in (0,1)$ by
\begin{equation} \label{delta-choice}
\Lambda(\delta) + \rho_N(p) - B = \mu \ln t + \Lambda_1,
\qquad\text{i.e.}\qquad p \ln \frac{1}{\delta} = B - \rho_N(p) + \mu \ln t + \Lambda_1.
\end{equation}
Since $1 \le u^{p-1}/t^{p-1}$ and $u^{p-2} \le u^{p-1}/t$ on $\set{u > t}$, \eqref{levelA} becomes
\begin{equation} \label{level2}
\int_{\set{u > t}} \Big[\Lambda_1 - \mu \ln \frac{u}{t}\Big]\, u^{p-1} (u-t)\, dx
\ \le\ \Big(\frac{\mathcal K(\delta)}{t^{p-1}} + \frac{\mathcal K'(\delta)}{t}\Big)
\int_{\set{u > t}} u^{p-1} (u-t)\, dx.
\end{equation}

\begin{lemma} \label{lem:admissible}
Let $\Lambda_1 = \Lambda_1(t) := \dfrac{p^2 \theta}{2N}\, \ln t$ and let $\delta$ be given by
\eqref{delta-choice}. Then there is a $t_1 = t_1(N,p,\mu,B,\Omega,\mathcal N_u) \ge e$ with
\begin{equation} \label{admissible}
\frac{\mathcal K(\delta)}{t^{p-1}} + \frac{\mathcal K'(\delta)}{t} \ \le\ \frac{\Lambda_1(t)}{4}
\qquad \text{for all } t \ge t_1.
\end{equation}
\end{lemma}

\begin{proof}
By \eqref{qnorms} and \eqref{delta-choice},
\[
\norm[L^p]{q_\delta} \le \kappa_p\, \delta^{-N/p'}
= \kappa_p \exp \Big(\frac{N(p-1)}{p^2}\big(B - \rho_N(p) + \mu \ln t + \Lambda_1\big)\Big)
\]
\[
= \kappa\, t^{\frac{\mu N(p-1)}{p^2}}\, e^{\frac{N(p-1)}{p^2} \Lambda_1},
\qquad \kappa := \kappa_p\, e^{\frac{N(p-1)}{p^2}\, (B - \rho_N(p))},
\]
and with $\Lambda_1 = \frac{p^2\theta}{2N} \ln t$ the last factor is $t^{(p-1)\theta/2}$. Since
$\frac{\mu N(p-1)}{p^2} = (p-1)(1-\theta)$,
\[
\frac{\mathcal K(\delta)}{t^{p-1}} \le c_p \kappa \pnorm{u}^{p-1}\, t^{-(p-1)\theta/2}
+ c_p C_{N,\halfthin p} \pnorm[p-1]{u}^{p-1}\, t^{1-p}.
\]
Similarly
$\norm[L^{p'}]{q_\delta} \le \kappa_{p'}\, \delta^{-N/p} = \kappa'\, t^{1-\theta} t^{\theta/2}$,
where $\kappa' := \kappa_{p'}\, e^{\frac{N}{p^2} (B - \rho_N(p))}$, so
$\mathcal K'(\delta)/t \le (p-1) \kappa' \pnorm{u}\, t^{-\theta/2}
+ (p-1) C_{N,\halfthin p} \pnorm[1]{u}\, t^{-1}$. Every exponent of $t$ is negative while
$\Lambda_1(t)/4$ grows like $\ln t$, so \eqref{admissible} holds for $t$ large.
\end{proof}

\begin{proposition} \label{prop:tail}
Set, for $\tau > 0$,
\[
S(\tau) = \int_{\set{u > \tau}} u^p\, dx, \qquad
S_{\ln}(\tau) = \int_{\set{u > \tau}} u^p \ln \frac{u}{\tau}\, dx = \int_\tau^\infty \frac{S(s)}{s}\, ds.
\]
Then there are $C_\ast = C_\ast(N,p,\mu) > 0$ and $\tau_1 < \infty$ with
\begin{equation} \label{tail}
S(\tau) \ \le\ \frac{C_\ast}{\ln \tau}\; S_{\ln}(\tau) \qquad \text{for all } \tau \ge \tau_1.
\end{equation}
\end{proposition}

\begin{proof}
Let $t \ge t_1$, let $\Lambda_1$ and $\delta$ be as in Lemma \ref{lem:admissible}, and put
$P(t) = \int_{\set{u > t}} u^{p-1} (u-t)\, dx$. By \eqref{level2} and \eqref{admissible},
\begin{equation} \label{tail1}
\frac{3 \Lambda_1}{4}\, P(t) \ \le\ \mu \int_{\set{u > t}} \ln \frac{u}{t}\, u^{p-1} (u-t)\, dx.
\end{equation}
Put $\gamma := e^{\Lambda_1/(8\mu)}$. On $\set{t < u \le \gamma t}$ we have
$\mu \ln(u/t) \le \Lambda_1/8$, so that part of the right-hand side of \eqref{tail1} is at most
$\frac{\Lambda_1}{8} P(t)$. Hence, using $u - t \le u$ and $\mu \ln \gamma = \Lambda_1/8$,
\[
\frac{5 \Lambda_1}{8}\, P(t) \ \le\ \mu \int_{\set{u > \gamma t}} u^p \ln \frac{u}{t}\, dx
= \frac{\Lambda_1}{8}\, S(\tau) + \mu\, S_{\ln}(\tau), \qquad \tau := \gamma t.
\]
Enlarging $t_1$ so that $\Lambda_1(t_1) \ge 8 \mu \ln 4$, we have $\gamma \ge 4$ and therefore
\[
P(t) \ \ge\ \int_{\set{u > \gamma t}} u^{p-1}(u-t)\, dx
\ \ge\ \Big(1 - \frac{1}{\gamma}\Big) S(\tau) \ \ge\ \frac{3}{4}\, S(\tau),
\]
whence $\frac{15 \Lambda_1}{32} S(\tau) \le \frac{\Lambda_1}{8} S(\tau) + \mu S_{\ln}(\tau)$, i.e.,
\begin{equation} \label{tail3}
\frac{11\, \Lambda_1}{32}\, S(\tau) \ \le\ \mu\, S_{\ln}(\tau).
\end{equation}
Finally, $\tau = t \exp \big(\frac{\Lambda_1}{8\mu}\big) = t^{1+\nu}$ with
$\nu = \frac{p^2 \theta}{16 \mu N}$, so $\ln t = \frac{\ln \tau}{1+\nu}$ and
$\Lambda_1 = \frac{p^2\theta}{2N(1+\nu)} \ln \tau$. Inserting this into \eqref{tail3} gives
\eqref{tail} with $C_\ast = \frac{64 \mu N (1+\nu)}{11 p^2 \theta}$ and
$\tau_1 = t_1^{1+\nu}$. The identity $S_{\ln}(\tau) = \int_\tau^\infty S(s)\, ds/s$ is Fubini's
theorem applied to $\ln(u/\tau) = \int_\tau^u ds/s$.
\end{proof}

\subsection{Proof of Theorem \ref{thm:Linfty} \texorpdfstring{$(ii)$}{(ii)}}

\begin{proof}[Proof of Theorem \ref{thm:Linfty} $(ii)$]
{\em Step 1. $u^+ \in L^\infty$.} Put $x_1 = \ln \tau_1$ and, for $x \ge x_1$,
$f(x) = S(e^x) \ge 0$ and $F(x) = S_{\ln}(e^x) = \int_x^\infty f$. Then $f$ is nonincreasing and,
by Proposition \ref{prop:tail},
\begin{equation} \label{gronwall}
f(x) \le \frac{C_\ast}{x}\, F(x) \qquad \text{for all } x \ge x_1.
\end{equation}
Fix an integer $m > 1 + C_\ast$. By Fubini,
\[
\int_{x_1}^\infty x^{m-1} f(x)\, dx
= \frac{1}{m} \int_{\set{u > e^{x_1}}} u^p \Big[(\ln u)^m - x_1^m\Big] dy
\ \le\ \frac{1}{m} \int_\Omega u^p \big(\lplus u\big)^m\, dy,
\]
which is finite by part $(i)$. Write $J := \int_{x_1}^\infty x^{m-1} f < \infty$ and
$J_R := \int_{x_1}^R x^{m-1} f$. By \eqref{gronwall} and an integration by parts,
\[
J_R \le C_\ast \int_{x_1}^R x^{m-2} F(x)\, dx
= \frac{C_\ast}{m-1} \Big[R^{m-1} F(R) - x_1^{m-1} F(x_1) + J_R\Big].
\]
Since $R^{m-1} F(R) = R^{m-1} \int_R^\infty f \le \int_R^\infty x^{m-1} f \to 0$ as
$R \to \infty$, letting $R \to \infty$ gives
$J \le \frac{C_\ast}{m-1} \big[J - x_1^{m-1} F(x_1)\big] \le \frac{C_\ast}{m-1} J$. As
$C_\ast/(m-1) < 1$ and $J \ge 0$, we get $J = 0$, hence $f \equiv 0$ on $(x_1,\infty)$ and
\begin{equation} \label{crude}
\norm[L^\infty(\Omega)]{u^+} \le \tau_1 < \infty.
\end{equation}

{\em Step 2. The sharp bound.} Now that $M := \norm[\infty]{u^+}$ is finite, \eqref{A} gives
\eqref{Ac} with the {\em constant} $c \equiv \Lambda_M := B + \mu \lplus M$, so we may choose
$\delta \in (0,1)$ by
\[
\Lambda(\delta) = 1 + \Lambda_M + \abs{\rho_N(p)},
\qquad\text{i.e.}\qquad
\delta = \varrho\, \max \set{1,M}^{-\mu/p},
\]
\[
\varrho := e^{-(1 + B + |\rho_N(p)|)/p} \in (0,1),
\]
for which $\Lambda(\delta) + \rho_N(p) - \Lambda_M \ge 1$. Then the left-hand side of
\eqref{levelA} is at least $\int_{\set{u>t}} u^{p-1}(u-t)\, dx$, while, as in \eqref{level2}, the
right-hand side is at most $\big(\mathcal K(\delta) t^{1-p} + \mathcal K'(\delta) t^{-1}\big)
\int_{\set{u>t}} u^{p-1}(u-t)\, dx$. Consequently $u \le t$ a.e.\! as soon as
$\mathcal K(\delta) t^{1-p} + \mathcal K'(\delta) t^{-1} < 1$, whence
\begin{equation} \label{M-bound}
M \ \le\ \max \set{\big(2 \mathcal K(\delta)\big)^{1/(p-1)},\ 2 \mathcal K'(\delta)}.
\end{equation}
By \eqref{qnorms} and the choice of $\delta$, with $\mathcal M := \max \set{1,M}$,
\[
\norm[L^p]{q_\delta} \le \kappa_p \varrho^{-N/p'} \mathcal M^{\frac{\mu N(p-1)}{p^2}}
= c\, \mathcal M^{(p-1)(1-\theta)},
\qquad
\norm[L^{p'}]{q_\delta} \le c\, \mathcal M^{1-\theta},
\]
so $\mathcal K(\delta) \le c\, \mathcal N_u^{p-1} \big(\mathcal M^{(p-1)(1-\theta)} + 1\big)$ and
$\mathcal K'(\delta) \le c\, \mathcal N_u \big(\mathcal M^{1-\theta} + 1\big)$. If $M \le 1$,
\eqref{M-bound} gives $M \le c'\, \mathcal N_u$. If $M > 1$, then $\mathcal M = M$ and
\eqref{M-bound} yields one of
\[
M^{p-1} \le c\, \mathcal N_u^{p-1} M^{(p-1)(1-\theta)}, \quad
M^{p-1} \le c\, \mathcal N_u^{p-1}, \quad
M \le c\, \mathcal N_u M^{1-\theta}, \quad
M \le c\, \mathcal N_u,
\]
that is, $M^\theta \le c\, \mathcal N_u$ or $M \le c\, \mathcal N_u$. In every case
$M \le C \max \set{\mathcal N_u, \mathcal N_u^{1/\theta}}$.
\end{proof}

\begin{remark}
Only Step 2 is quantitative. Step 1 serves solely to make $M$ finite, and the crude bound
\eqref{crude} it produces plays no role in the final estimate. Note also that the constant
$C_\ast$ of Proposition \ref{prop:tail} never needs to be small, since part $(i)$ supplies
$\int_\Omega u^p (\lplus u)^m$ for {\em every} $m$. Both steps break down at $\mu = p^2/N$. The
absorption \eqref{eps-choice} fails, and the exponent $-(p-1)\theta/2$ in Lemma
\ref{lem:admissible} vanishes, so no choice of $\Lambda_1(t)$ growing with $t$ is admissible.
This is consistent with \eqref{scaling-inv}.
\end{remark}

\section*{Acknowledgement}
The first author gratefully acknowledges the financial support of the Anusandhan National Research Foundation (ANRF), India, under Grant No.~ANRF/\allowbreak ARGM/\allowbreak 2025/\allowbreak 000272/\allowbreak MTR.

\def\cprime{$''$}

\end{document}